\documentclass[11pt]{amsart}
\usepackage[T1]{fontenc}
\usepackage{graphicx}
\usepackage{amsthm,amsmath,amssymb,amsfonts,amscd}
\usepackage{graphicx}
\usepackage{needspace}

\usepackage{tikz}
\usepackage{tikz-cd}
\usetikzlibrary{calc, angles, quotes}

\usepackage[all]{xy}
\usepackage{enumitem}
\usepackage{booktabs}
\usepackage{subcaption}
\usepackage{xcolor,hyperref,fancyhdr,etoolbox}

\usepackage{subfiles}
\usepackage{multicol}

\setlist{itemsep=0.5em, parsep=0pt}

\makeatletter
\newcommand{\mysection}[1]{%
  \begingroup
  \let\addcontentsline\@gobblethree
  \section*{#1}%
  \endgroup
}
\makeatother

\newcommand{\hide}[1]{}

\newcommand{\Z}{\mathbb{Z}}
\newcommand{\R}{\mathbb{R}}

\newcommand{\Q}{\mathbb{Q}}

\newcommand{\B}{\mathcal{B}}
\newcommand{\G}{\mathcal{G}}

\newcommand{\F}{\mathcal{F}}
\newcommand{\D}{\mathcal{D}}

\newcommand{\car}{\mathbf{1}}
\newcommand{\Ha}{\mathcal{H}}

\DeclareMathOperator{\diam}{diam}
\DeclareMathOperator{\dist}{dist}
\DeclareMathOperator{\inter}{int}
\DeclareMathOperator{\cl}{cl}

\DeclareMathOperator{\proj}{proj}
\DeclareMathOperator{\Lip}{Lip}
\DeclareMathOperator{\conv}{conv}

\DeclareMathOperator{\Child}{Ch}
\DeclareMathOperator{\Sib}{Sib}
\DeclareMathOperator{\Bad}{Bad}
\DeclareMathOperator{\VBad}{VBad}
\DeclareMathOperator{\Good}{Good}
\DeclareMathOperator{\QGood}{QGood}
\DeclareMathOperator{\Stop}{Stop}
\DeclareMathOperator{\Chop}{Chop}
\DeclareMathOperator{\Roots}{Roots}
\DeclareMathOperator{\Subtrees}{Subtrees}

\numberwithin{equation}{section}

\theoremstyle{plain}
\newtheorem*{mainthm}{Main Theorem}
\newtheorem{theorem}{Theorem}[section]
\newtheorem{lemma}[theorem]{Lemma}
\newtheorem{problem}[theorem]{Problem}

\newtheorem{corollary}[theorem]{Corollary}

\theoremstyle{definition}
\newtheorem{definition}[theorem]{Definition}

\theoremstyle{remark}
\newtheorem{remark}[theorem]{Remark}

\hypersetup{ colorlinks=true, linkcolor=black, filecolor=black, urlcolor=black }
\def\proof{\noindent {\it Proof. $\, $}}

\title{Very weak local John implies weak local John} %%%%%%%%%%%%
\author{Jaume Capdevila Jové}

\date{\today}


\thanks{Partially supported by grant PID2024-160507NB-I00 funded by MICIU (Spain).}
\address{\parbox{0.8\textwidth}{
  Departament de Matemàtiques, Universitat Autònoma de Barcelona,\\
  Bellaterra (Barcelona), Catalonia
}}
\email{jaume.capdevila.jove@uab.cat}

\begin{document}

\begin{abstract}
We prove that if an open set $\Omega \subset \R^{n+1}$ has $n$-uniformly rectifiable boundary and satisfies an interior corkscrew condition, the so-called weak local John condition is equivalent to an apparently weaker quantitative connectivity condition, which we call the very weak local John condition. This yields an improvement of the geometric characterization of the solvability of the $L^{p}$ Dirichlet problem for some $1 < p < \infty$ or, equivalently, of the weak-$A_{\infty}$ property.

Since the local John condition trivially implies the very weak local John condition, our result also answers in the affirmative a question posed by Tapiola and Tolsa: under the assumption of $n$-uniformly rectifiable boundary, the local John condition implies the weak local John condition.
\end{abstract}

\maketitle
\tableofcontents

\section{Introduction}

\emph{Quantitative connectivity} conditions often appear when searching for geometric characterizations of the ``non-smooth'' domains where some good analytic properties from PDE and harmonic analysis are preserved. A particularly relevant example is that of the $L^{p}$ Dirichlet problem, a natural quantitative counterpart of the classical Dirichlet problem where the boundary data is assumed to be continuous.

Throughout this work, $\Omega$ will always denote an open set of $\R^{n+1}$, not necessarily connected. Furthermore, unless otherwise stated, we will assume that $\Omega$ has $n$-Ahlfors-David regular boundary. Let us recall the definition. We denote by $\Ha^{n}$ the $n$-dimensional Hausdorff measure, and by $r(B)$ the radius of a ball $B$ (which we always assume to be closed).

\begin{definition}\textbf{($n$-Ahlfors-David regular, $n$-ADR for short).}\label{D:ADR}
We say that a set $E \subset \R^{n+1}$ is $n$-ADR if it is closed, and there is some constant $C \geq 1$ such that for every ball $B$ centered at $E$ with $0 < r(B) < \diam(E)$, we have
\begin{equation}
\label{EQ:ADR}
    C^{-1}r(B)^{n}\leq \Ha^{n}(E \cap B) \leq Cr(B)^{n}.
\end{equation}
\end{definition}

In most results a corkscrew condition will also appear, the definition of which we recall now.

\begin{definition}\textbf{(Corkscrew condition).}\label{D:corkscrew}
    We say $\Omega$ satisfies an \emph{interior corkscrew condition} if there is $\tau \in (0,1/2)$ such that for every ball $B_{0}$ centered at $\partial \Omega$ with $0 < r(B_{0}) < \diam(\partial \Omega)$, there is a ball $B \subset \Omega \cap B_{0}$ such that $r(B) \geq \tau r(B_{0})$.
    The center of such a ball $B$ is called a \emph{corkscrew point} of $\Omega \cap B_{0}$ (when necessary, we write $\tau$-corkscrew point to make the parameter explicit). We say $\Omega$ satisfies an \emph{exterior corkscrew condition} if balls $B$ as before can be found such that $B \subset B_{0}\setminus \Omega$.
\end{definition}

Returning to the Dirichlet problem, we begin by describing the non-tangential maximal operator $N_{\ast}$. For a function $u$ in $\Omega$, we define $N_{\ast}u$ as a function on $\partial \Omega$ by
\begin{equation*}
    N_{\ast}u(\xi) = \sup_{x \in \Gamma_{\alpha}(\xi)}|u(x)|,
\end{equation*}
where $\Gamma_{\alpha}(\xi)$ is the cone of some fixed aperture $\alpha > 1$ at $\xi \in \partial \Omega$ defined by
\begin{equation*}
    \Gamma_{\alpha}(\xi) = \left\{x \in \Omega: |x - \xi| < \alpha \dist(x, \partial \Omega)\right\}.
\end{equation*}
We say that a function $u$ in $\Omega$ converges non-tangentially to a function $f$ on $\partial \Omega$ if $u(x) \to f(\xi)$ as $x \to \xi$ inside $\Gamma_{\alpha}(\xi)$ for $\sigma$-a.e. $\xi \in \partial \Omega$, where $\sigma = \Ha^{n}|_{\partial \Omega}$. Then, given $1 < p < \infty$, we say the \emph{$L^{p}$ Dirichlet problem is solvable in $\Omega$} if the following holds: there is a constant $C$ such that for every $f \in L^{p}(\partial \Omega)$, the solution to the Dirichlet problem with data $f$ is well defined as $u(x) = \int_{\partial \Omega}f\,d\omega^{x}$ for each $x \in \Omega$ (where $\omega^{x}$ denotes the harmonic measure for $\Omega$ with pole $x$), converges to $f$ non-tangentially, and satisfies the estimate
\begin{equation*}
    \|N_{\ast}u\|_{L^{p}(\partial \Omega)} \leq C\|f\|_{L^{p}(\partial \Omega)}.
\end{equation*}

It is well known that solvability of the $L^{p}$ Dirichlet problem for some $1 < p < \infty$ is equivalent to the so-called \emph{weak-$A_{\infty}$ property} of the harmonic measure (see \cite{HLE}). The latter is a condition on quantitative absolute continuity of harmonic measure with respect to the surface measure on the boundary of $\Omega$ (for the precise definition, see \cite{AHMMT20}).

Assuming an interior corkscrew condition, it was known that weak-$A_{\infty}$ implies that $\partial \Omega$ is $n$-uniformly rectifiable ($n$-UR, for short; see Definition \ref{D:UR}) \cite{HLMN}. However, $n$-UR alone is not enough for the converse: Bishop and Jones \cite{BJ} constructed a domain in the plane with $1$-UR boundary for which weak-$A_{\infty}$ fails. On the other hand, Azzam \cite{AZZ} (preprint from 2017) characterized the \emph{$A_{\infty}$ property}, which is strictly stronger than weak-$A_{\infty}$, in terms of $n$-UR boundary together with a quantitative connectivity condition called \emph{semi-uniformity} (see Definition \ref{D:uniform}). It was then natural to expect that weak-$A_{\infty}$ could be characterized by $n$-UR boundary together with some quantitative connectivity condition weaker than semi-uniformity. Finding this exact condition became an important open problem.

In 2020, Azzam, Hofmann, Martell, Mourgoglou and Tolsa \cite{AHMMT20} showed that, assuming an interior corkscrew condition, weak-$A_{\infty}$ is equivalent to $n$-UR boundary plus a quantitative connectivity condition much weaker than semi-uniformity, which they called the \emph{weak local John condition}. Consequently, they also obtained a purely geometric characterization of the solvability of the $L^{p}$ Dirichlet problem for some $1 < p < \infty$. Their result is the following.

\begin{theorem}\label{AHMMT}\textbf{\emph{(Azzam, Hofmann, Martell, Mourgoglou, Tolsa, 2020).}}
    Let $\Omega \subset \R^{n+1}$ be an open set with $n$-ADR boundary satisfying an interior corkscrew condition. Then, the following are equivalent:
    \begin{enumerate}
        \item $\partial \Omega$ is $n$-uniformly rectifiable and $\Omega$ satisfies the weak local John condition.
        \item $\Omega$ satisfies an interior big pieces of chord-arc domains condition (IBPCAD).
        \item The harmonic measure for $\Omega$ satisfies the weak-$A_{\infty}$ property.
        \item The $L^{p}$ Dirichlet problem is solvable in $\Omega$ for some $1 < p < \infty$.
    \end{enumerate}
\end{theorem}

The main result of the present work (see the \hyperref[THM:MAIN]{Main Theorem} below) is that, under the assumptions of Theorem \ref{AHMMT} and assuming $n$-UR boundary, the weak local John condition is equivalent to an apparently even weaker quantitative connectivity condition, which we call the \emph{very weak local John condition}. In this way, we obtain an improvement of the previous geometric characterization.

Our result has further consequences. First, it answers in the affirmative a question posed by Tapiola and Tolsa \cite{TT23}, as we explain in the next section after introducing all the ``local John conditions''. Second, it also refines the IBPCAD characterization that appears in the second statement of Theorem \ref{AHMMT}, as we discuss in Section \ref{SEC:intro chord-arc}.

\subsection{Local John conditions, the main theorem and an open problem}
\label{SEC:intro local John}

The following definitions are informal; the precise (and parameter-dependent) ones are presented in Section \ref{SEC:definitions}.

\medskip

Given $D \geq 1$, a \emph{non-tangential path} from a point $x \in \Omega$ to a point $\xi \in \cl(\Omega)$ (where $\cl(\Omega) = \Omega \cup \partial \Omega$ denotes the closure of $\Omega$) is a simple rectifiable curve $\gamma$ with endpoints $x$ and $\xi$ such that for every $z \in \gamma$,
\begin{equation*}
    \Ha^{1}(\gamma[z, \xi]) \leq D\dist(z, \partial \Omega),
\end{equation*}
where $\gamma[z, \xi]$ is the portion of the curve $\gamma$ between the points $z$ and $\xi$. Roughly speaking, it is a curve that connects two points, where typically the endpoint sits on the boundary, in a way that at every point along the trajectory it ``stays quantitatively away'' from the boundary compared to the distance left to reach the endpoint. In the next definitions, the implicit constant $D$ and other parameters that may appear are always assumed to be uniform.

The first quantitative connectivity condition that appeared in the lineage of the weak local John condition is the (global) \emph{John condition}. This terminology was introduced in \cite{MS}, but the condition was first used by Fritz John in \cite{John}. Roughly speaking, the John condition requires that there exists one point in $\Omega$ from which there is a non-tangential path to every point in $\cl (\Omega)$.

More recently, a localized version of this notion, called the \emph{local John condition} (LJ, for short), was introduced in \cite{HMT}. This condition states that for every ball $B$ centered at $\partial \Omega$, there is a corkscrew point of $\Omega \cap B$ from which there is a non-tangential path to every point in $\partial \Omega \cap B$. In the paper mentioned above, and also in \cite{TT23}, it was proven that some weak boundary Poincaré inequalities hold in $2$-sided local John domains (meaning that both $\Omega$ and $\R^{n+1}\setminus \cl(\Omega)$ satisfy LJ). Among other works, LJ was also used in \cite{MT} in connection with the regularity problem for the Laplace equation, and in \cite{AMV} to guarantee that a particular trace map from some function spaces on the inside of a domain to the Haj\l{}asz--Sobolev space on the boundary is surjective and bounded. 

The \emph{weak local John condition} (WLJ, for short) requires, roughly speaking, that from each point $y$ in $\Omega$ there are non-tangential paths to every point on a big part of the boundary near $y$. Let us be a bit more precise. Given a point $y \in \Omega$, we set
\begin{equation*}
\Delta_{y} = \partial \Omega \cap B(y, 2\dist(y, \partial \Omega)).
\end{equation*}
It is required that there is a subset $F$ of $\Delta_{y}$ satisfying $\sigma(F) \geq \theta \sigma(\Delta_{y})$ such that there is a non-tangential path from $y$ to every point of $F$.

Now, we assume that $\Omega$ satisfies an interior corkscrew condition. Under this assumption, it is easy to see that WLJ has an equivalent formulation: roughly speaking, that for every ball $B$ centered at $\partial \Omega$, and \emph{from every} corkscrew point $z$ of $\Omega \cap B$, there are non-tangential paths to every point of a subset $F_{z} \subset \partial\Omega \cap B$ with $\sigma(F_{z}) \geq \theta\,\sigma(\partial\Omega \cap B)$. We prove this equivalence in Remark \ref{R:WLJ UVWLJ}. Although the first formulation of WLJ is the one used in \cite{AHMMT20} and in the proof of our results, it will be more enlightening to use the latter formulation for the following discussion.

Observe the following ``one''/``every'' (corkscrew points) and ``big part''/``all'' (of the boundary) dichotomies. On one hand, LJ requires, for every ball $B$ centered at the boundary, the existence of \emph{one} corkscrew point with non-tangential access to \emph{all} of $\partial \Omega \cap B$. On the other hand, WLJ requires, for every $B$, that \emph{every} corkscrew point has non-tangential access merely to a \emph{big part} of $\partial \Omega \cap B$. The latter reduction is the reason why WLJ was introduced as a ``weak'' version of LJ. It is not clear, however, how to pass from the existence of \emph{one}
corkscrew point with non-tangential access to \emph{every} corkscrew point
having non-tangential access. Therefore, despite what their names seem to imply, it is not a priori obvious whether or not LJ should imply WLJ, even under the assumption of $n$-UR boundary. This question was first formally posed as an open problem by Tapiola and Tolsa; see Problem 8.8 in \cite{TT23}. Conversely, it is easy to see that WLJ does not imply LJ: indeed, the interior of
\begin{equation*}
    B(0,1)\setminus \{(x,0):x \in [0,1]\}
\end{equation*}
is a domain satisfying WLJ but not LJ (the latter fails by considering balls with decreasing radius centered at the point $(1,0)$).

We define the \emph{very weak local John condition} (VWLJ, for short) as the condition requiring that for each ball $B$ centered at $\partial \Omega$, there is \emph{one} corkscrew point with non-tangential access to a \emph{big part} of $\partial \Omega \cap B$. In other words, we keep the weak aspect of WLJ, but also reduce from ``every'' to ``one'' corkscrew point with non-tangential access; it is then clear that both LJ and WLJ imply VWLJ (although for WLJ it is true only under an interior corkscrew assumption). Let us be a bit more precise (see Definition \ref{D:VWLJ} for all the details): VWLJ requires that for every $B$ centered at $\partial \Omega$, there is a corkscrew point of $\Omega \cap B$ from which there is a non-tangential path to every point in a subset $F \subset \partial \Omega \cap B$ satisfying $\sigma(F) \geq \theta \sigma(\partial\Omega \cap B)$. To the best of the author's knowledge, this condition has not been used in the literature before.

\medskip

The following is the main result of the paper.

\begin{mainthm}
\label{THM:MAIN}
    Let $\Omega \subset \R^{n+1}$ be an open set with $n$-uniformly rectifiable boundary. If $\Omega$ satisfies the very weak local John condition, then it also satisfies the weak local John condition.
\end{mainthm}

An immediate consequence is that, under the assumption of $n$-UR boundary, LJ implies WLJ, thus giving a solution to the question raised by Tapiola and Tolsa. Moreover, due to Theorem \ref{AHMMT}, under the assumptions of the latter we obtain that VWLJ together with $n$-UR boundary is equivalent to the solvability of the $L^{p}$ Dirichlet problem for some $1 < p < \infty$ and to the weak-$A_{\infty}$ property, which yields a refinement of the geometric assumptions required for these.

It remains an open question whether the statement of the \hyperref[THM:MAIN]{Main Theorem} holds true merely with an $n$-ADR boundary assumption; it is not known even with LJ in place of VWLJ, as was already observed by Tapiola and Tolsa \cite{TT23}.

\begin{problem}\label{PB}
    Let $\Omega \subset \R^{n+1}$ be an open set with $n$-ADR boundary (not necessarily $n$-UR) satisfying VWLJ (or LJ). Does $\Omega$ satisfy WLJ?
\end{problem}

\subsection{Consequences for big pieces of chord-arc domains}
\label{SEC:intro chord-arc}

The previous discussion has an analogue in terms of big pieces of chord-arc domains. The notions mentioned here are formally defined in Section \ref{SEC:chord-arc}.

A domain (with $n$-ADR boundary) is called \emph{chord-arc} if it has both interior and exterior corkscrews and is \emph{uniform}. The latter is a quantitative connectivity condition stronger than semi-uniformity and much stronger than all local John conditions (see Definition \ref{D:uniform}).

We say $\Omega$ satisfies the \emph{big pieces of chord-arc domains condition} (BPCAD, for short) if, roughly speaking, for every ball $B$ centered at $\partial \Omega$, there is a corkscrew point $x_{B}$ of $\Omega \cap B$ and a chord-arc subdomain $\Omega_{B} \subset \Omega \cap B$ around $x_{B}$ (i.e., such that $x_{B}$ is also a corkscrew point for $\Omega_{B}$ in an appropriate sense), and such that $\partial \Omega_{B}$ and $\partial \Omega$ intersect in a big part of $\partial \Omega \cap B$. This is the analogue of VWLJ. If we upgrade from ``one corkscrew with a chord-arc subdomain around it'' to ``every corkscrew has a chord-arc subdomain around it'', we arrive at the analogue of WLJ: it is called \emph{interior big pieces of chord-arc domains} (IBPCAD, for short), and it is the condition that appears in the second statement of Theorem \ref{AHMMT}.

As a corollary of the \hyperref[THM:MAIN]{Main Theorem}, we obtain that BPCAD implies IBPCAD, which is the analogue, for chord-arc domains, of the fact that VWLJ implies WLJ (assuming $n$-UR boundary). More precisely, we have the following.

\begin{corollary}
\label{COR}
    Let $\Omega \subset \R^{n+1}$ be an open set with $n$-ADR boundary satisfying an interior corkscrew condition. Then, the following are equivalent:
    \begin{enumerate}
        \item $\partial \Omega$ is $n$-uniformly rectifiable and $\Omega$ satisfies VWLJ.
        \item $\partial \Omega$ is $n$-uniformly rectifiable and $\Omega$ satisfies WLJ.
        \item $\Omega$ satisfies IBPCAD.
        \item $\Omega$ satisfies BPCAD.
    \end{enumerate}
\end{corollary}

As an interesting consequence, we find that BPCAD also characterizes the equivalent conditions of Theorem \ref{AHMMT}, which is an improvement of the IBPCAD characterization.

Let us discuss where each implication of Corollary \ref{COR} comes from. First, it is a result of \cite{AHMMT20} that an open set with $n$-UR boundary satisfying WLJ also satisfies IBPCAD. Then, analogously to what happens between WLJ and VWLJ, it is clear that under an interior corkscrew condition, IBPCAD implies BPCAD. Moreover, it is standard to see that BPCAD implies VWLJ (and that IBPCAD implies WLJ); we discuss this in Remark \ref{R:BPCAD AND VWLJ}. Furthermore, BPCAD implies $n$-UR boundary: the boundary of a chord-arc domain is $n$-UR (because interior and exterior corkscrews imply $n$-UR boundary, a result that dates back to the works of David and Jerison \cite{DJ} and Semmes \cite{SEM}), and an $n$-ADR set with big pieces of $n$-UR sets is also $n$-UR (see \cite{DS2}). Finally, the result of this paper---the \hyperref[THM:MAIN]{Main Theorem}---is the missing piece to close the chain of implications.

\subsection{Overview of the proof}

The proof proceeds through an intermediate notion, which we call a non-tangential proxy (NTP, for short; see Definition \ref{D:good subsets}): roughly speaking, an auxiliary open set $W \subset \R^{n+1}\setminus \partial \Omega$ with mildly good geometric properties from whose points one has non-tangential access to a large portion of $\partial\Omega$, and which wraps around $\partial \Omega$. By the latter, we mean that $\partial \Omega \subset \partial W$. The good geometric properties we require are that $W$ satisfies an interior corkscrew condition and that $\partial W$ has upper $n$-growth (i.e., that it satisfies the upper inequality of Eq. \eqref{EQ:ADR}).

In Section \ref{SEC:part1}, we show that the existence of an NTP implies WLJ (see Theorem \ref{THM:thm 1}). To begin with, it is a consequence of a result by Azzam \cite{A} (whose methods have origins in the work of David and Jerison \cite{DJ} and Semmes \cite{SEM}) that the exterior corkscrew condition alone yields IBPCAD (in fact, interior big pieces of Lipschitz subdomains), and thus WLJ. Therefore, the difficulty lies entirely in the absence of exterior corkscrews. The usefulness of an NTP is that it makes up for that absence: if $W$ is an NTP, then $\Omega \setminus W$ satisfies an exterior corkscrew condition. Consequently, an adaptation of Azzam's arguments grants non-tangential access from interior points of $\Omega\setminus W$ to a large portion of $\partial (\Omega \setminus W) \subset \partial \Omega \cup \partial W = \partial W$. Finally, from the accessible points which do not already belong to $\partial \Omega$, by definition of NTP we have other non-tangential paths to a big part of $\partial \Omega$, and concatenating the two paths yields the desired access. This part does not require the $n$-UR assumption. However, it is essential that $\partial W$ has upper $n$-growth; otherwise, the large portion of $\partial W$ that we reach non-tangentially need not translate into a big part of $\partial \Omega$.

In Section \ref{SEC:part2}, we construct an NTP for $\Omega$, assuming that it satisfies VWLJ and that $\partial \Omega$ is $n$-UR. The machinery used is that of the dyadic lattice for an $n$-ADR set and the bilateral version of the Corona decomposition of an $n$-UR set. The latter is used crucially to guarantee the upper $n$-growth of the boundary of the constructed NTP.

\section{Notation and definitions}
\label{SEC:definitions}

We begin with some general notation and conventions.

\begin{itemize}
    \item We will sometimes write $a \lesssim b$ (resp., $a \gtrsim b$) to denote that $a \le Cb$ (resp., $a \ge C^{-1}b$) for some constant $C > 1$, referred to as \emph{comparability constant}. If both $a \lesssim b$ and $a \gtrsim b$ hold, we write $a \approx b$. If the comparability constants depend on relevant parameters, it will be explicitly stated; otherwise, they depend only on $n$ or on universal constants.
    \item The closed $(n+1)$-dimensional ball centered at $x$ with radius $r$ will be denoted by $B(x,r)$. Given $\lambda > 0$ and $B = B(x,r)$, we denote $\lambda B = B(x, \lambda r)$.
    \item We let $\Ha^{n}$ denote the $n$-dimensional Hausdorff measure, normalized so that $\Ha^{n}(B) = \diam(B)^{n}$ for an $n$-dimensional ball $B$.
    \item For a Borel set $A \subset \R^{n+1}$, we let $\car_{A}$ denote the indicator function of $A$.
    \item For a Borel set $A \subset \R^{n+1}$, we let $\inter(A)$, $\cl(A)$ and $\partial A$ denote the interior, the closure and the boundary of $A$, respectively.
    \item For a Borel set $A \subset \R^{n+1}$ and $\epsilon > 0$, we denote the closed $\epsilon$-neighbourhood of $A$ by $A(\epsilon) = \{x \in \R^{n+1}:\dist(x, A) \leq \epsilon\}$.
    \item Given any countable set $\mathcal{I}$, we denote its cardinality by $|\mathcal{I}|$.
    \item Given an affine $n$-dimensional plane $P \subset \R^{n+1}$ and a point $x \in \R^{n+1}$, we denote by $\proj_{P}(x)$ the projection of $x$ onto $P$.
\end{itemize}

\begin{definition}\textbf{(Uniformly rectifiable set).}\label{D:UR}
We say an $n$-ADR set $E \subset \R^{n+1}$ is \emph{$n$-uniformly rectifiable} (\emph{$n$-UR}, for short) if it contains ``big pieces of Lipschitz images'' of $\R^{n}$: there exist constants $M > 1, \lambda > 0$ such that for each $x \in E$ and $r \in (0, \diam(E))$, there is a Lipschitz mapping $\rho = \rho_{x, r} : \R^{n}\to \R^{n+1}$ with $\Lip(\rho) \leq M$, such that
\begin{equation*}
    \Ha^{n}\left(E \cap B(x,r) \cap \rho\left(\left\{z \in \R^{n}:|z| < r\right\}\right)\right) \geq \lambda r^{n}.
\end{equation*}
\end{definition}

The above is the most common way to present $n$-UR sets, because it makes it clear that they are a quantitative version of $n$-rectifiable sets (see \cite{mattila} and \cite{DS2} for an introduction to the theory of rectifiable sets and  uniformly rectifiable sets, respectively). However, the property of $n$-UR sets that we will use is the bilateral version of the Corona decomposition, presented in Lemma \ref{L:bilateral corona decomposition} (which is actually another equivalent formulation of $n$-UR sets).

\medskip

The following is the essential notation we will use concerning open sets.

\begin{itemize}
    \item We will always denote by $\Omega$ an open set of $\R^{n+1}$ with $n$-ADR boundary, but not necessarily connected.
    \item Usually, points in $\partial \Omega$ are denoted by Greek letters such as $\xi, \zeta$, while points in $\Omega$ are denoted by Latin letters such as $x, y, z$.
    \item Given $x \in \R^{n+1}\setminus \partial \Omega$, we write $\delta(x) = \dist(x, \partial \Omega)$.
    \item We will denote $\sigma = \Ha^{n}|_{\partial \Omega}$.
    \item Given $\xi \in \partial \Omega$ and $r > 0$, we denote the surface ball by $\Delta(\xi, r) = \partial \Omega \cap B(\xi, r)$.
\end{itemize}

The following is some notation specific to paths.

\begin{itemize}
    \item We will always denote a simple rectifiable curve or path by the letter $\gamma$, and assume it is pa\-ram\-e\-trized by arc-length unless otherwise stated. Abusing notation, when necessary, we will treat $\gamma$ both as a function and as its image.
    \item Given $x, y \in \gamma$, we denote by $\gamma[x,y]$ the portion of the curve $\gamma$ between points $x$ and $y$.
    \item Given points $x, y \in \R^{n+1}$, $[x,y]$ denotes the line segment between them, as a path from $x$ to $y$.
\end{itemize}

\begin{definition}\textbf{(Non-tangential path, non-tangential access).}
    Given $D \geq 1$, we say $\gamma$ is a $D$-\emph{non-tangential path} (also known as a $D$-\emph{carrot path}) from $x \in \Omega$ to $y \in \cl(\Omega)$ if for every $z \in \gamma$,
    \begin{equation}
        \label{EQ:non-tangential path}
        \Ha^{1}(\gamma[z, y]) \leq D\delta(z).
    \end{equation}
    Given points $x \in \Omega$ and $y \in \cl(\Omega)$, we say $x$ \emph{has $D$-non-tangential access to} $y$ if there is a $D$-non-tangential path from $x$ to $y$. Similarly, given $F \subset \cl(\Omega)$, we say $x$ \emph{has $D$-non-tangential access to} $F$ if it has $D$-non-tangential access to every point $y \in F$. We will often omit the parameter $D$ when the specific value is not relevant.
\end{definition}

The next lemma covers the trivial fact that the concatenation of two non-tangential paths yields a non-tangential path.

\begin{lemma}
\label{L:carrot curve union}
    If $\gamma_{1}$ is a $D_{1}$-non-tangential path from $x \in \Omega$ to $y \in \Omega$ and $\gamma_{2}$ is a $D_{2}$-non-tangential path from $y \in \Omega$ to $z \in \cl(\Omega)$, then $\gamma_{1}\cup \gamma_{2}$ is a $D_{3}$-non-tangential path from $x$ to $z$, where $D_{3}$ depends only on $D_{1}$ and $D_{2}$.
\end{lemma}

\proof Let $\gamma = \gamma_{1}\cup \gamma_{2}$, and take a point $w \in \gamma$. If $w \in \gamma_{2}$, the inequality holds trivially with parameter $D_{2}$.  If $w \in \gamma_{1}$, first notice $\delta(y) \leq \delta(w) + \Ha^{1}(\gamma_{1}[w, y])$, so $\Ha^{1}(\gamma_{2}) \leq D_{2}\delta(w) + D_{2}\Ha^{1}(\gamma_{1}[w, y])$. Therefore,
\begin{equation*}
\begin{split}
    \Ha^{1}(\gamma[w, z]) &= \Ha^{1}(\gamma_{1}[w, y]) + \Ha^{1}(\gamma_{2})\\
    & \leq (1 + D_{2})\Ha^{1}(\gamma_{1}[w, y]) + D_{2}\delta(w)\\
    & \leq (D_{1} + D_{2}+D_{1}D_{2})\delta(w),
\end{split}
\end{equation*}
so $\gamma$ is $D_{3}$-non-tangential, where $D_{3}+1 = (D_{1}+1)(D_{2}+1)$. \qed

\medskip

For the following definitions, we consider parameters $D >  2$, $\theta \in (0,1]$ and $N \geq 2$.

\begin{definition} \textbf{(Local John condition).}
\label{D:LJ}
    We say $\Omega$ satisfies the $D$-\emph{local John condition} if for every $\xi \in \partial \Omega$ and $0 < r < \diam(\partial\Omega)$, there is a $D^{-1}$-corkscrew point of $\Omega \cap B(\xi, r)$ that has $D$-non-tangential access to $\Delta(\xi, r)$.
\end{definition}

\begin{definition}\textbf{(Weak local John condition).}
\label{D:WLJ}
    We say $\Omega$ satisfies the ($D$, $\theta$, $N$)-\emph{weak local John condition} if for every $y \in \Omega$, there is a Borel set
\begin{equation*}
    F \subset \Delta_{y}^{N} = \partial \Omega \cap B(y, N\delta(y)) 
\end{equation*}
with $\sigma(F) \geq \theta\sigma(\Delta_{y})$ such that $y$ has $D$-non-tangential access to $F$, where we denote $\Delta_{y} = \Delta_{y}^{2}$.
\end{definition}

\begin{definition}\textbf{(Very weak local John condition).}
\label{D:VWLJ}
We say $\Omega$ satisfies the ($D$, $\theta$)-\emph{very weak local John condition} if for every $\xi \in \partial \Omega$ and $0 < r < \diam(\partial \Omega)$, there is a $D^{-1}$-corkscrew point $z$ of $\Omega \cap B(\xi, r)$ and a Borel set $F \subset \Delta(\xi,r)$ with $\sigma(F) \geq \theta\sigma(\Delta(\xi,r))$ such that $z$ has $D$-non-tangential access to $F$.
\end{definition}

\begin{definition}\textbf{(LJ, WLJ, VWLJ).}
    We say $\Omega$ satisfies the \emph{local John condition (LJ)}, the \emph{weak local John condition (WLJ)}, or the \emph{very weak local John condition (VWLJ)}, if there are some $D$, $\theta$ and $N$ such that $\Omega$ satisfies the $D$-local John condition, the $(D, \theta, N)$-weak local John condition, or the $(D, \theta)$-very weak local John condition, respectively.
\end{definition}

Observe that both LJ and VWLJ imply an interior corkscrew condition, which is why it is not assumed in the \hyperref[THM:MAIN]{Main Theorem}. This is not the case for WLJ: the cuspidal domain
\begin{equation*}
    \left\{(x,y) \in \R^{2} : y > \sqrt{|x|}\right\}
\end{equation*}
has $1$-UR boundary and satisfies WLJ, but fails the interior corkscrew condition (at the origin), and hence VWLJ.

\begin{remark}\label{R:WLJ R2}
If $\Omega$ satisfies $(D, \theta, N)$-WLJ, then it satisfies $(1+2D, \theta', 2)$-WLJ, with constant $\theta'$ which depends only on $\theta$, $N$ and the $n$-ADR constant of $\partial \Omega$.

Indeed, for any $y \in \Omega$, we let $\xi_{y} \in \partial \Omega$ be a point such that $|\xi_{y} - y| = \delta(y)$. Then, we pick the point $y' \in \Omega$ contained in the line segment between $y$ and $\xi_{y}$ such that $\delta(y') = |y' - \xi_{y}| = (2N)^{-1}\delta(y)$. By the $(D, \theta, N)$-WLJ, there is a set $F \subset \Delta_{y'}^{N} \subset \Delta_{y}$ to which $y'$ has $D$-non-tangential access. The line segment $[y, y']$ is a $1$-non-tangential path from $y$ to $y'$: for each $z \in [y, y']$, we have $\delta(z) = |z - y'| + |y' - \xi_{y}| \geq |z-y'|$, which is the remaining length of the segment. Therefore, we have $(1+2D)$-non-tangential access from $y$ to $F$ (applying Lemma \ref{L:carrot curve union}). Finally, by the $n$-ADR we have $\sigma(F) \geq \theta \sigma(\Delta_{y'}) \gtrsim \theta \delta(y')^{n} = (2N)^{-n}\theta \delta(y)^{n}$.
\end{remark}

Recall the discussion of Section \ref{SEC:intro local John} about the ``one corkscrew''/``every corkscrew'' and ``big part''/``all'' dichotomies. In the next remark, we show that WLJ is equivalent to an ``every corkscrew'' formulation of it. As a consequence, under an interior corkscrew condition, WLJ implies VWLJ.

\begin{remark}
\label{R:WLJ UVWLJ}
    Let $\Omega \subset \R^{n+1}$ have $n$-ADR boundary. Then, the following are equivalent:
    \begin{enumerate}
        \item $\Omega$ satisfies $(D, \theta, 2)$-WLJ (as in Definition \ref{D:WLJ}) for some $D > 2$ and $\theta \in (0,1]$.
        \item For every $\tau \in (0, 1/2)$, there are $D_{\tau} > 2$ and $\theta_{\tau} \in (0,1]$ such that for every $\xi \in \partial \Omega$ and $0 < r < \diam(\partial \Omega)$, and \emph{for every} $\tau$-corkscrew point $z$ of $\Omega \cap B(\xi, r)$, there is a Borel set $F_{z} \subset \Delta(\xi,r)$ with $\sigma(F_{z}) \geq \theta_{\tau}\sigma(\Delta(\xi,r))$ such that $z$ has $D_{\tau}$-non-tangential access to $F_{z}$.
    \end{enumerate}
    For the implication (1) to (2), let $z$ be a $\tau$-corkscrew point of $\Omega \cap B(\xi, r)$, so that $\delta(z) > \tau r$ and $|z - \xi| \leq (1-\tau)r$, and let $w$ be the first point of the line segment $[z, \xi]$ such that $\delta(w) = \tau r/2$. Then, $[z, w]$ is a $(2/\tau)$-non-tangential path, and $\Delta_{w} \subset \Delta(\xi, r)$. Applying WLJ to the point $w$ produces a set $F \subset \Delta_{w}$ to which $w$ has $D$-non-tangential access, and which satisfies
    \begin{equation*}
        \sigma(F) \geq \theta \sigma(\Delta_{w}) \gtrsim \theta \delta(w)^{n} = 2^{-n}\theta \tau^{n} r^{n} \gtrsim \theta \tau^{n}\sigma(\Delta(\xi, r)),
    \end{equation*}
    with comparability constant depending only on the $n$-ADR constant of $\partial \Omega$. By Lemma \ref{L:carrot curve union}, $z$ has $D_{\tau}$-non-tangential access to $F$, where $D_{\tau} \approx D/\tau$. For the implication (2) to (1), let $y \in \Omega$ and denote by $\xi_{y} \in \partial \Omega$ a point such that $|\xi_{y} - y| = \delta(y)$. Then, $y$ is a $\tau$-corkscrew point of $\Omega \cap B(\xi_{y}, 2\delta(y))$ for every $\tau \in (0, 1/2)$. Therefore, applying (2) with any such $\tau$, we find a set $F_{y} \subset \Delta(\xi_{y}, 2\delta(y)) \subset \Delta_{y}^{3}$ such that $y$ has $D_{\tau}$-non-tangential access to $F_{y}$ and that
    \begin{equation*}
        \sigma(F_{y}) \geq \theta_{\tau} \sigma(\Delta(\xi_{y}, 2\delta(y))) \gtrsim \theta_{\tau} \delta(y)^{n} \gtrsim \theta_{\tau} \sigma(\Delta_{y}),
    \end{equation*}
    with comparability constant depending only on the $n$-ADR constant of $\partial \Omega$. Remark \ref{R:WLJ R2} yields $N = 2$.
\end{remark}

\subsection{Related quantitative connectivity conditions}
\label{SEC:chord-arc}

In this section, we formally define the remaining quantitative connectivity notions that appeared in the introduction, and discuss some properties.

\begin{definition}\label{D:uniform}\textbf{(Uniform and semi-uniform domains).}
    Let $C_{\text{U}} > 1$. We say a domain $\Omega \subset \R^{n+1}$ is $C_{\text{U}}$-\emph{uniform} if for every $x, y \in \cl(\Omega)$ there is a path $\gamma \subset \cl(\Omega)$ between $x$ and $y$ such that
    \begin{equation}
    \label{EQ:cigar path}
        \min\left\{\Ha^{1}(\gamma[x, z]), \Ha^{1}(\gamma[z, y])\right\} \leq C_{\text{U}}\delta(z)
    \end{equation}
    for every $z \in \gamma$, and
    \begin{equation}
    \label{EQ:bounded turning}
        \Ha^{1}(\gamma) \leq C_{\text{U}}|x-y|.
    \end{equation}
    Paths satisfying Eq. \eqref{EQ:cigar path} and Eq. \eqref{EQ:bounded turning} are called \emph{cigar paths} and paths with \emph{bounded turning}, respectively. We say $\Omega$ is \emph{$C_{\text{\emph{U}}}$-semi-uniform} if the same holds between points $x \in \Omega$ and $\xi \in \partial \Omega$.
\end{definition}

\begin{remark}
There are other equivalent formulations of uniform and semi-uniform domains. First, one may change the condition on cigar paths by replacing the left-hand side of Eq. \eqref{EQ:cigar path} with $\min\{|x-z|, |z - y|\}$, i.e., replacing the arc-length distance with the Euclidean distance. The condition is different for particular paths, but the class of domains is the same. Using either of the two formulations, it can be proven that a domain is uniform if and only if it satisfies the interior corkscrew and Harnack chain conditions: a proof of this can be found in \cite{AHMNT}. A similar characterization of semi-uniformity in terms of Harnack chains can also be given; see Theorem 2.3 in \cite{AZZ}.
\end{remark}

Uniform domains were introduced by Martio and Sarvas \cite{MS}, and semi-uniform domains by Aikawa and Hirata \cite{AH}. By definition, a uniform domain is semi-uniform. But the converse is not true: a standard example is the slit disk, i.e., the interior of
\begin{equation*}
    B(0, 1)\setminus \{(x, 0):x \in [-1/2, 1/2]\},
\end{equation*}
which is semi-uniform but not uniform. Notice that unlike non-tangential paths, the condition that defines cigar paths is symmetric in its endpoints. It is immediate to see that a $D$-non-tangential path is a cigar path, but it is not true that a general non-tangential path is of bounded turning, except when the endpoint sits on the boundary.

\medskip

Following the ``one corkscrew''/``every corkscrew'' and ``big part''/``all'' dichotomies again, there is one last condition one may consider besides LJ, WLJ and VWLJ: roughly speaking, that for each $B$, and from \emph{every} corkscrew point of $\Omega \cap B$, we have non-tangential access to \emph{all} of $\partial \Omega \cap B$. We may call that the \emph{strong local John condition}. In the next remark, we prove that some possible formulation of the latter is implied by semi-uniformity.

\begin{remark}
\label{R:cigar path}
Suppose $\Omega \subset \R^{n+1}$ is a $C_{\text{U}}$-semi-uniform domain. Then, the following holds: for every $\tau \in (0, 1/2)$, $\xi \in \partial \Omega$ and $r > 0$, every $\tau$-corkscrew point $x$ of $\Omega \cap B(\xi, r)$ has $D$-non-tangential access to $\Delta(\xi, r)$, where $D$ depends only on $C_{\text{U}}$ and $\tau$.

Indeed, let $\gamma$ be a $C_{\text{U}}$-cigar path with $C_{\text{U}}$-bounded turning from a $\tau$-corkscrew point $x$ of $\Omega \cap B(\xi, r)$ to a point $\zeta \in \Delta(\xi, r)$. Let $z_{0}$ be the point in $\gamma$ such that $\Ha^{1}(\gamma[x, z_{0}]) = \Ha^{1}(\gamma[z_{0}, \zeta])$. If $z \in \gamma[z_{0}, \zeta]$, Eq. \eqref{EQ:non-tangential path} is satisfied trivially with constant $C_{\text{U}}$. Suppose $z \in \gamma[x, z_{0}]$. First, if $|x - z| \geq \tau r /2$, using that $\Ha^{1}(\gamma) \leq C_{\text{U}}|x - \zeta| \leq C_{\text{U}}2r$, we obtain
\begin{equation*}
    C_{\text{U}}\delta(z) \geq \Ha^{1}(\gamma[x, z]) \geq \tau r/2 \geq \tau (4C_{\text{U}})^{-1}\Ha^{1}(\gamma).
\end{equation*}
Finally, if $|x - z| < \tau r/2$, then
\begin{equation*}
    \delta(z) \geq \tau r/ 2 \geq \tau (4C_{\text{U}})^{-1} \Ha^{1}(\gamma).
\end{equation*}
So, $\gamma$ is $D$-non-tangential with $D \approx C_{\text{U}}^{2}/\tau$.
\end{remark}

\begin{definition}\textbf{(NTA and chord-arc domains).} We say that $\Omega$ is an \emph{NTA (non-tangentially accessible) domain} if it is uniform and satisfies an exterior corkscrew condition. If $\Omega$ is NTA and $\partial \Omega$ is $n$-ADR, we say it is a \emph{chord-arc domain}.
\end{definition}

We are ready to define the ``big pieces of chord-arc domains conditions'' we discussed in the introduction.

\begin{definition}\label{D:IBPCAD}\textbf{(IBPCAD).}
We say that $\Omega$ has \emph{interior big pieces of chord-arc domains (IBPCAD)} if there exist constants $\tau \in (0,1/2)$, $\theta \in (0, 1]$ and $N \geq 2$ such that for every $x \in \Omega$ with $\delta(x) < \diam(\partial \Omega)$, there is a chord-arc domain $\Omega_{x} \subset \Omega$ satisfying
\begin{itemize}
    \item $x \in \Omega_{x}$,
    \item $\dist(x, \partial \Omega_{x}) > \tau \delta(x)$,
    \item $\diam(\Omega_{x}) \leq N \delta(x)$,
    \item $\sigma\left(\partial \Omega_{x} \cap \Delta_{x}^{N}\right) \geq \theta \delta(x)^{n}$,
    \item the chord-arc constants of the domains $\Omega_{x}$ are uniform in $x$.
\end{itemize}
\end{definition}

\begin{definition}\label{D:BPCAD}\textbf{(BPCAD).}
We say that $\Omega$ has \emph{big pieces of chord-arc domains (BPCAD)} if there are constants $\tau \in (0, 1/2)$ and $\theta \in (0, 1]$ such that for every $\Delta = \Delta(\xi, r)$, where $\xi \in \partial \Omega$ and $0 < r < \diam(\partial \Omega)$, there is a $\tau$-corkscrew point $x_{\Delta}$ of $\Omega \cap B(\xi, r)$ and a chord-arc domain $\Omega_{\Delta}$ such that
\begin{itemize}
    \item $x_{\Delta} \in \Omega_{\Delta}$,
    \item $\dist(x_{\Delta}, \partial \Omega_{\Delta}) > \tau r$,
    \item $\Omega_{\Delta} \subset B(\xi, r)\cap \Omega$,
    \item $\sigma(\partial \Omega_{\Delta} \cap \Delta) \geq \theta \sigma(\Delta)$,
    \item the chord-arc constants of the domains $\Omega_{\Delta}$ are uniform in $\Delta$.
\end{itemize}
\end{definition}

One can easily prove that under an interior corkscrew condition, IBPCAD implies BPCAD. It holds because IBPCAD is the ``for every corkscrew'' version of BPCAD, in an analogous way as with WLJ and VWLJ (we discussed this in Section \ref{SEC:intro chord-arc}). We leave the details to the reader.

\begin{remark}
    \label{R:BPCAD AND VWLJ}
By Remark \ref{R:cigar path} we know that a chord-arc domain satisfies the strong local John condition: every corkscrew point has non-tangential access to all of the boundary close to it. Therefore, that BPCAD implies VWLJ follows almost by definition (and analogously, that IBPCAD implies WLJ).

Indeed, let $\xi \in \partial \Omega$ and $0 < r < \diam(\partial \Omega)$. Set $\Delta = \Delta(\xi, r)$ and let $x_{\Delta}$ be a $\tau$-corkscrew point of $\Omega\cap B(\xi, r)$ and $\Omega_{\Delta}$ be a chord-arc domain as in Definition \ref{D:BPCAD}. Take a point $\zeta \in \partial \Omega_{\Delta}\cap \partial \Omega$, and notice that $x_{\Delta}$ is a $(\tau/2)$-corkscrew point of $\Omega_{\Delta}\cap B(\zeta, 2r)$. Then, $x_{\Delta}$ has $D$-non-tangential access to $\partial \Omega_{\Delta} \cap B(\zeta, 2r)$, where $D$ depends only on $\tau$ and the chord-arc constants. The non-tangential paths are so with respect to $\Omega_{\Delta}$, but since $\delta(z) \geq \dist(z, \partial \Omega_{\Delta})$ for $z \in \Omega_{\Delta}\subset \Omega$, they are also non-tangential with respect to $\Omega$. Therefore, $x_{\Delta}$ has non-tangential access to $F = \partial \Omega_{\Delta} \cap \Delta$, which satisfies $\sigma(F) \geq \theta \sigma(\Delta)$.
\end{remark}

\Needspace{6\baselineskip}
\section{Non-tangential proxy and weak local John}
\label{SEC:part1}

We introduce an auxiliary definition.

\begin{definition}\label{D:good subsets}\textbf{(Non-tangential proxy, NTP for short).}
Let $\Omega \subset \R^{n+1}$ be an open set with $n$-ADR boundary. We say an open set $W \subset \R^{n+1}\setminus \partial \Omega$ is a \emph{non-tangential proxy} (\emph{NTP}, for short) \emph{for} $\Omega$ if there are constants $\tau \in (0, 1/2)$, $C_{1} > 1$, $D_{1} > 2$, $\theta_{1} \in (0, 1]$ and $N_{1} \geq 2$ such that:
\begin{enumerate}
    \item it satisfies an interior corkscrew condition with parameter $\tau$,
    \item its boundary has upper $n$-growth, namely $\Ha^{n}(\partial W \cap B(x, r)) \leq C_{1}r^{n}$ for all $x \in \R^{n+1}$ and $r > 0$,
    \item $\partial \Omega \subset \partial W$, and
    \item for any $x \in \cl(W)\cap \Omega$, there is a Borel set $F \subset \partial \Omega \cap B(x, N_{1}\delta(x))$ with $\sigma(F) \geq \theta_{1}\delta(x)^{n}$ such that $x$ has $D_{1}$-non-tangential access to $F$.
\end{enumerate}
We say $\Omega$ \emph{satisfies NTP} if there exists a non-tangential proxy for $\Omega$.
\end{definition}

Notice that we do not require $W \subset \Omega$. Assuming $\Omega$ has interior corkscrews, if it satisfies WLJ then it trivially satisfies NTP: $\Omega$ itself is an NTP for $\Omega$ if $\Omega$ is bounded or $\partial \Omega$ is unbounded, and otherwise so is the interior of $\Omega \cap B(\xi, 2\diam(\partial \Omega))$, for any $\xi \in \partial \Omega$. The result of this section, Theorem \ref{THM:thm 1}, states that the converse is also true.

\begin{theorem}
\label{THM:thm 1}
     Let $\Omega$ be an open set of $\R^{n+1}$ with $n$-ADR boundary. If $\Omega$ satisfies NTP, then it satisfies WLJ (with parameters that depend only on the $n$-ADR constant of $\partial \Omega$ and the parameters of the NTP).
\end{theorem}

\proof Let $W$ be an NTP for $\Omega$, and denote $\mu = \Ha^{n}|_{\partial W}$. We will denote the parameters defining $W$ as they appear in Definition \ref{D:good subsets}. We assume that $\tau$ is not too large (which is harmless), say less than $1/14$ and also less than a dimensionality constant which appears in Lemma \ref{L:quantitative lebesgue diff} below. Fix a point $y \in \Omega$, and denote $B_{y} = B(y, \delta(y))$.

\medskip

First, suppose $(B_{y}/2)\cap W \neq \varnothing$, and let $x$ be a point in this intersection. Since $B_{y}/2 \subset \Omega$, we have $x \in W \cap \Omega$. Notice also that $\delta(y)/2 \leq \delta(x) \leq (3/2)\delta(y)$. By property (4) of NTP there is a subset $F \subset \partial \Omega \cap B(x, N_{1}\delta(x)) \subset \Delta_{y}^{(3N_{1}+1)/2}$ with $\sigma(F) \geq \theta_{1}\delta(x)^{n} \geq 2^{-n}\theta_{1}\delta(y)^{n}$ such that there is a $D_{1}$-non-tangential path from $x$ to every point in $F$. The line segment $[y, x]$ is a $1$-non-tangential path. Joining it to the non-tangential paths from $x$ to the points of $F$ and applying Lemma \ref{L:carrot curve union}, we obtain that $y$ has $(1+2D_{1})$-non-tangential access to $F$.

\medskip

Therefore, we may assume that $(B_{y}/2)\cap W = \varnothing$. We take a point $\xi_{y} \in \partial \Omega$ such that $\delta(y) = |\xi_{y} - y|$, which by property (3) of NTP is contained in $\partial W$. For simplicity, we denote $r = \delta(y)$. We may further assume that $r < \diam(\partial \Omega)/ 2$: otherwise, take a point $y' \in [y, \xi_{y}]$ which satisfies $\delta(y') = \diam(\partial \Omega) /4$, apply the result for that case, and then join $y$ to $y'$ via a line segment (we leave the details to the reader).

Now, using property (1) of NTP, there exists a corkscrew point $x$ such that $B_{1} = B(x, 2\tau r) \subset W \cap B(\xi_{y}, 2r)$. We also consider $B_{0} = B(y, \tau r)$, i.e., the ball centered at $y$ with half the radius of $B_{1}$. Notice that $B_{1} \subset W$, whereas $B_{0} \subset \Omega \setminus W$. Furthermore, we let $e = (y-x)/|y-x|$ be the unit vector pointing from $x$ to $y$, and $h = |y-x|$ be the distance between them, which satisfies $r/2 < h < 3r$. Next, we define
\begin{equation*}
    T = \conv(B_{0}\cup B_{1}),
\end{equation*}
where $\conv(A)$ denotes the convex hull of the set $A$, and also
\begin{equation*}
    \Lambda = \partial W \cap T.
\end{equation*}
By elementary geometry we have $T \subset B(y, 4r)$. Furthermore, $T \subset B(x + eh/2, 2r)$, so by property (2) of NTP we obtain
\begin{equation}
\label{EQ:bound L}
    \Ha^{n}(\Lambda) \leq C_{1}(2r)^{n}.
\end{equation}

Next, we introduce some more notation. First, let $\mathbb{S}^{n} = \{v \in \R^{n+1}:|v| = 1\}$ be the set of unit vectors. For each $v \in \mathbb{S}^{n}$, let $P_{v}$ be the $n$-dimensional hyperplane that contains $y$ and has normal vector $v$, and $\proj_{P_{v}}$ be the projection of $\R^{n+1}$ onto $P_{v}$. We denote by $\angle(u,v)$ the geodesic distance in $\mathbb{S}^{n}$ between the unit vectors $u,v$, which coincides with the angle between them. Given a unit vector $u$ and a set $A \subset \mathbb{S}^{n}$, we denote the distance between $u$ and $A$ as $\angle(u, A) = \inf_{v \in A} \angle(u,v)$, as usual. Now, given an angle $\varphi > 0$, let
\begin{equation*}
    S(v, \varphi) = \{u \in \mathbb{S}^{n}:\angle(u,v) \leq \varphi\}
\end{equation*}
be the ball of $\mathbb{S}^{n}$ centered at $v$ of radius $\varphi$ with respect to the distance $\angle$. Finally, we set
\begin{equation*}
    S = S(e, \tau/3),
\end{equation*}
and $\nu = \Ha^{n}|_{S}$.

\medskip

\noindent \emph{Claim 1.} For every $v \in S$ and $z \in T$, we have
\begin{equation*}
    \left|\proj_{P_{v}}(z) - y\right| \leq 5\tau r.
\end{equation*}

This claim follows from elementary geometry. We omit the details for now, and include them, for completeness, at the end of the section.

\medskip

Now, for each $\xi \in \Lambda$ and $v \in S$, we consider the path $\gamma_{\xi, v}$ defined as
\begin{equation}
\label{EQ:cone path}
    \gamma_{\xi, v}(t) = \proj_{P_{v}}(\xi)(1-t) + \xi t,\quad t \in [0,1].
\end{equation}
This path goes from $\proj_{P_{v}}(\xi)$ to $\xi$ along a straight line of direction $(-v)$. Then, we let
\begin{equation*}
    \mathcal{P} = \left\{(\xi, v) \in \Lambda\times S:\gamma_{\xi, v}\setminus \{\xi\} \subset \Omega \setminus W\right\}.
\end{equation*}

\medskip

\noindent \emph{Claim 2.} The set $\mathcal{P}$ is Borel, so it is $(\mu\times \nu)$-measurable.

\medskip

We also postpone the proof of the previous claim to the end of the section, to avoid interrupting the geometric argument. Now, for each $\xi \in \Lambda$ and $v \in S$, we define the following slices of $\mathcal{P}$,
\begin{equation*}
\begin{split}
    \Lambda_{v} &= \{\xi \in \Lambda:(\xi, v) \in \mathcal{P}\},\\
    S_{\xi} &= \{v \in S:(\xi, v) \in \mathcal{P}\},
\end{split}
\end{equation*}
which are also Borel and thus $\mu$-measurable and $\nu$-measurable, respectively.

\medskip

\noindent \emph{Claim 3.} For every $v \in S$, we have $B_{0}\cap P_{v} \subset \proj_{P_{v}}(\Lambda_{v})$.

\medskip

Fix a unit vector $v \in S$ and a point $z \in B_{0}\cap P_{v}$, and consider the path
\begin{equation*}
    \gamma(t) = z - h v t, \quad t \in [0,1].
\end{equation*}
By construction, $\proj_{P_{v}}(\gamma(t)) = z$ for every $t \in [0,1]$. Now, on one hand, $\gamma(0) = z \in B_{0}\cap P_{v} \subset \Omega \setminus W$. On the other hand, using that $|v - e| \leq \angle(v, e) \leq \tau/3$,
\begin{equation*}
\begin{split}
    |\gamma(1) - x| & =  |z - y  + (y-x)- hv| \\ & \leq |z - y| + h|e-v| 
      \leq \tau r + h\angle(v, e) \leq \tau r+h\tau / 3 \leq 2\tau r,
\end{split}
\end{equation*}
hence $\gamma(1) \in B_{1} \subset W$. Since $\gamma$ exits $\Omega \setminus W$ at some point, there must be one $t_{0} \in (0,1)$ such that $\gamma(t_{0}) \in \partial (\Omega \setminus W) \subset \partial \Omega \cup \partial W$ and $\gamma(t) \in \Omega \setminus W$ for every $0 \leq t < t_{0}$ (take $t_{0} = \sup\{0 < t < 1:\gamma(s) \in \Omega \setminus W\text{ for all $0 < s < t$}\}$). By property (3) of NTP, $\gamma(t_{0}) \in \partial W$. Since $T$ is convex and contains the two endpoints of $\gamma$, which is a segment, it contains all of its points. In particular, it contains $\xi = \gamma(t_{0})$. Now, observe that $\gamma_{\xi, v}$ is precisely the path $\gamma|_{[0, t_{0}]}$, up to reparametrization. Since $\gamma|_{[0, t_{0}]}\setminus \{\xi\} \subset \Omega \setminus W$, the point $\xi$ belongs to $\Lambda_{v}$ by definition, so $z \in \proj_{P_{v}}(\Lambda_{v})$. This holds for every $z \in B_{0} \cap P_{v}$, which proves the claim.

\medskip

As an immediate consequence, we obtain that
\begin{equation}
\label{EQ:beta ineq}
    \mu(\Lambda_{v}) \geq \Ha^{n}(\proj_{P_{v}}(\Lambda_{v})) \geq \Ha^{n}(B_{0}\cap P_{v}) = (2\tau r)^{n}.
\end{equation}
Now, we fix parameters $0 < \beta < \tau^{n}C_{1}^{-1}$ and $\theta_{2} = 2^{n}(\tau^{n}-\beta C_{1}) > 0$, and define
\begin{equation*}
    G_{\beta} = \{\xi \in \Lambda: \nu(S_{\xi}) \geq \beta \nu(S)\}.
\end{equation*}

\medskip

\noindent \emph{Claim 4.} We have $\mu(G_{\beta}) \geq \theta_{2} r^{n}$.

\medskip

Using Eq. \eqref{EQ:beta ineq} and Tonelli's theorem (applied to $\car_{\mathcal{P}}$, which is Borel by Claim 2), we obtain
\begin{equation*}
    \begin{split}
        (2\tau r)^{n} & \leq \frac{1}{\nu(S)}\int_{S}\mu(\Lambda_{v}) d\nu(v) \\
        & = \frac{1}{\nu(S)}\int_{\Lambda}\nu(S_{\zeta})d\mu(\zeta) \\
        & \leq \mu(G_{\beta}) + \int_{\Lambda \setminus G_{\beta}} \frac{\nu(S_{\zeta})}{\nu(S)}d\mu(\zeta).
    \end{split}
\end{equation*}
By definition, $\nu(S_{\zeta}) < \beta \nu(S)$ for each $\zeta \in \Lambda\setminus G_{\beta}$, hence
\begin{equation*}
    \int_{\Lambda\setminus G_{\beta}}\frac{\nu(S_{\zeta})}{\nu(S)}d\mu(\zeta) \leq \beta \mu(\Lambda) \leq \beta C_{1}(2r)^{n},
\end{equation*}
where in the last inequality we have used Eq. \eqref{EQ:bound L}. By rearranging the previous expressions and using the definition of $\beta$ and $\theta_{2}$, the claim is proven.

\medskip

To ease notation, we will take $\beta = \tau^{n}/(C_{1}+2^{-n})$ which yields $\theta_{2} = \beta$, and denote $G = G_{\beta}$. This way we avoid introducing unnecessary parameters. However, it is interesting to see that $\beta$ only has an impact on the non-tangentiality constant, whilst $\theta_{2}$ only intervenes in the proportion of $\partial \Omega$ to which we have access, and we have some slight control on which one of the two we want to prioritize.

\medskip

To continue, we need a technical lemma. In spirit, it is a quantitative version for $n$-ADR measures of the Lebesgue differentiation theorem (or the density theorem for Radon measures). A proof in a general setting can be found in Chapter 14 of \cite{tolsa-prats}, but a simpler version will be enough for us. It is taken (slightly reformulated) from a work by Azzam \cite{A} (see Lemma 2.1 in that paper), so we skip the proof.

\begin{lemma}
    \label{L:quantitative lebesgue diff}
    There is $\alpha_{0} > 0$ (depending only on $n$) such that for all $\epsilon,\eta > 0$ there is $c_{0} > 0$ (depending on $n$, $\epsilon$ and $\eta$) such that the following holds: for every $\alpha \in (0, \alpha_{0})$ and every Borel set $A \subset S(e, \alpha)$ with $\Ha^{n}|_{\mathbb{S}^{n}}(A) \geq \epsilon \Ha^{n}|_{\mathbb{S}^{n}}(S(e, \alpha))$, there is $v_{A} \in A$ and $\varphi_{A} \in (c_{0}\alpha, \alpha)$ such that any $u \in S(v_{A}, \varphi_{A})$ satisfies $\angle(u, A) \leq \eta \varphi_{A}$.
\end{lemma}

We take $\epsilon = \beta$, $\eta = \tau /8$ and $\alpha = \tau /3$ (and assume $\alpha$ is less than the dimensionality constant $\alpha_{0}$). Then, for each $\xi \in G$ the set $S_{\xi}$ satisfies $\nu(S_{\xi}) \geq \beta \nu(S)$, so we may apply the previous lemma: we obtain a uniform $c_{0}$ (depending on $n$, $\tau$, $\beta$) such that for each $\xi \in G$ there is a vector $v_{\xi} \in S_{\xi}$ and an angle $\varphi_{\xi}$ satisfying
\begin{enumerate}
    \item $c_{0} \tau / 3 < \varphi_{\xi} < \tau /3$, and
    \item for every $u \in S(v_{\xi}, \varphi_{\xi})$, we have
    \begin{equation}
        \label{EQ:lemma conclusion}
        \angle\left(u, S_{\xi}\right) \leq \frac{\tau \varphi_{\xi}}{8}.
    \end{equation}
\end{enumerate}

For $z \in \R^{n+1}$, $v \in \mathbb{S}^{n}$, $\varphi > 0$ and $\rho > 0$, we define the cone centered at $z$ with radius $\rho$, along the axis $v$ and with angular aperture $\varphi$ in the standard way:
\begin{equation*}
    X(z, v, \varphi, \rho) = \left\{z' \in B(z, \rho): \frac{z' - z}{|z'-z|} \in S(v, \varphi) \right\}.
\end{equation*}
Now, for each $\xi \in G$ we denote $h_{\xi} = \left|\xi - \proj_{P_{v_{\xi}}}(\xi)\right|$, $\gamma_{\xi} = \gamma_{\xi, v_{\xi}}$ (recall the definition from Eq. \eqref{EQ:cone path}), and finally
\begin{equation*}
    X_{\xi} = X(\xi, v_{\xi}, \varphi_{\xi}/2, h_{\xi}).
\end{equation*}
Notice that $\gamma_{\xi}$ is the path that travels the axis of the cone $X_{\xi}$ from $\proj_{P_{v_{\xi}}}(\xi)$ to $\xi$, following direction $-v_{\xi}$.

\medskip

\noindent \emph{Claim 5.} For every $\xi \in G$, $X_{\xi} \setminus \{\xi\} \subset \Omega \setminus W$.

\medskip

We argue by contradiction, and assume there is some point $p \in (X_{\xi}\setminus \{\xi\})\cap(\Omega^{c}\cup W)$. Then, there must be a point $\zeta \in (X_{\xi}\setminus \{\xi\}) \cap \partial W$: since $\gamma_{\xi} \setminus \{\xi\} \subset \Omega \setminus W$, moving from $p$ to $\gamma_{\xi} \setminus \{\xi\}$ in a straight line we must necessarily cross $\partial W$ or $\partial \Omega$, hence $\partial W$. Consider the ball
\begin{equation}
\label{EQ:ball 2}
    B_{2} = B(\zeta, \sin(\varphi_{\xi}/2)|\zeta- \xi|).
\end{equation}
For each point $z \in B_{2}$, we denote by $u(z) = (z -  \xi)/|z - \xi| \in \mathbb{S}^{n}$ the unit vector pointing from $\xi$ to $z$. We will see that any such $z$ satisfies 
\begin{equation}
\label{EQ:angle 1}
    \angle(u(z), v_{\xi}) \leq \varphi_{\xi}.
\end{equation}
First, $\angle(u(\zeta), v_{\xi}) \leq \varphi_{\xi}/2$ by definition, because $\zeta \in X_{\xi}$. Then, we only need to observe that over points $z \in B_{2}$, the maximum of $\angle(u(z), u(\zeta))$ is achieved at points $\tilde{z} \in \partial B_{2}$ at which the line through $\xi$ and $\tilde{z}$ is tangent to $\partial B_{2}$, and in that case
\begin{equation*}
    \sin(\angle(u(\tilde{z}), u(\zeta)))|\zeta - \xi| = r(B_{2}) = \sin(\varphi_{\xi}/2)|\zeta - \xi|, 
\end{equation*}
so $\angle(u(\tilde{z}), u(\zeta)) = \varphi_{\xi}/2$. Therefore, for any $z \in B_{2}$ we have that $\angle(u(z), v_{\xi}) \leq \angle(u(z), u(\zeta)) + \angle(u(\zeta), v_{\xi}) \leq \varphi_{\xi}$, which proves Eq. \eqref{EQ:angle 1}. Now, by the corkscrew condition, and since $\zeta \in \partial W$, there is a corkscrew point $w$ of $W \cap B_{2}$ such that
\begin{equation}
\label{EQ:ball 3}
\begin{split}
    B_{3} = B(w, \tau \sin(\varphi_{\xi}/2)|\zeta - \xi|)& \subset W \cap B_{2}.
\end{split}
\end{equation}
Since $w$ is contained in $B_{2}$, by Eq. \eqref{EQ:angle 1} we have $\angle (u(w), v_{\xi}) \leq \varphi_{\xi}$, so Eq. \eqref{EQ:lemma conclusion} yields
\begin{equation}
\label{EQ:angle 2}
    \angle(u(w), S_{\xi}) \leq \tau \varphi_{\xi}/ 8.
\end{equation}

Now, let $\psi > 0$ be such that
\begin{equation*}
    \sin(\psi)|w - \xi| = r(B_{3}), 
\end{equation*}
which is the largest value $\angle(u(z), u(w))$ can take for $z \in B_{3}$ (similarly as above). We will show that
\begin{equation}
\label{EQ:shadow}
    v \notin S_{\xi} \quad \text{for every } v \in S \text{ such that } \angle(v, u(w)) < \psi/2.
\end{equation}
This implies $\angle(u(w), S_{\xi}) \geq \psi/2$. Using $|w - \xi| \leq |\zeta - \xi| + r(B_{2}) \leq (1 + \tau /6)|\zeta - \xi|$, and $\sin(\varphi_{\xi}/2) \geq \varphi_{\xi} / \pi$, we have
\begin{equation*}
    \frac{\psi}{2} > \frac{\tau \sin(\varphi_{\xi}/2)|\zeta - \xi|}{2|w-\xi|} \geq \frac{\tau \varphi_{\xi}}{2\pi(1 + \tau / 6)} > \frac{\tau \varphi_{\xi}}{8},
\end{equation*}
thus $\angle(u(w), S_{\xi}) > \tau \varphi_{\xi}/8$. This contradicts Eq. \eqref{EQ:angle 2}. Hence, it all amounts to proving Eq. \eqref{EQ:shadow}. Fix $v \in S$ with $\angle(v, u(w)) < \psi/2$, and let
\begin{equation*}
z_{\xi, v} = \xi + |w - \xi|v.
\end{equation*}
Then, we have
\begin{equation*}
    |z_{\xi, v} - w| = |w - \xi||v - u(w)| \leq |w - \xi|\angle(v, u(w)) < |w - \xi|\sin(\psi) = r(B_{3}),
\end{equation*}
so $z_{\xi, v} \in B_{3} \subset W$. Hence, it suffices to show that $z_{\xi, v} \in \gamma_{\xi, v}$, because then $\gamma_{\xi, v}\setminus\{\xi\} \not\subset \Omega \setminus W$, and so $v \notin S_{\xi}$ by definition. The path $\gamma_{\xi, v}$ is the line segment going from $\proj_{P_{v}}(\xi)$ to $\xi$ (in direction $-v$), and both $z_{\xi, v}$ and $\proj_{P_{v}}(\xi)$ lie on the ray from $\xi$ in direction $v$. Thus $z_{\xi, v} \in \gamma_{\xi, v}$ if and only if $|\xi - z_{\xi, v}| \leq |\xi - \proj_{P_{v}}(\xi)|$, which is guaranteed by the following claim.

\medskip

\noindent \emph{Claim 6.} If $|\xi - z_{\xi, v}| > |\xi - \proj_{P_{v}}(\xi)|$, then $z_{\xi, v} \in B_{y}/2$.

\medskip

The proof follows from elementary geometry, and we defer it to the end of the section. Since $z_{\xi, v} \in W$ and $W \cap (B_{y}/2) = \varnothing$, Claim 6 yields $|\xi - z_{\xi, v}| \leq |\xi - \proj_{P_{v}}(\xi)|$, which proves Eq. \eqref{EQ:shadow} and hence Claim 5.

\medskip

We are now ready to finish the proof. For each $\xi \in G$, the cones $X_{\xi}$ we just constructed grant non-tangential access: for each $z \in \gamma_{\xi}\setminus \{\xi\}$, we have
\begin{equation*}
        \delta(z) \geq \dist(z, W) \geq \dist(z, X_{\xi}^{c}) = \min\left\{|z-\xi|\sin(\varphi_{\xi} / 2), \left|z - \proj_{P_{v_{\xi}}}(\xi)\right|\right\}.
\end{equation*}
For any $z \in \gamma_{\xi}$ for which the smaller term inside the minimum is the first one, we have
\begin{equation*}
    \delta(z) \geq |z-\xi|\sin(\varphi_{\xi} / 2) \geq \sin(c_{0}\tau/6 ) \Ha^{1}(\gamma_{\xi}[z, \xi]),
\end{equation*}
where we have used the lower bound on $\varphi_{\xi}$ granted by Lemma \ref{L:quantitative lebesgue diff}. Let $z_{0}$ be the point of $\gamma_{\xi}$ closest to $\xi$ such that the second term is the smaller one. Then, $\gamma_{\xi}[z_{0}, \xi]$ is $D_{0}$-non-tangential, where $D_{0} = (\sin(c_{0}\tau/6 ))^{-1}$. Furthermore,
\begin{equation*}
    \left|z_{0} - \proj_{P_{v_{\xi}}}(\xi)\right| \leq |z_{0}-\xi|\sin(\varphi_{\xi} / 2) < \tau r, 
\end{equation*}
and using Claim 1 we obtain $z_{0} \in B_{y}/2$. Let $\gamma_{\xi}' = [y, z_{0}]\cup \gamma_{\xi}[z_{0}, \xi]$ be the path consisting of the line segment $[y, z_{0}]$, joined to $\gamma_{\xi}[z_{0}, \xi]$. Every $z \in [y, z_{0}]$ satisfies $\delta(z) \geq r / 2$, hence
\begin{equation*}
    \Ha^{1}\left(\gamma_{\xi}'[z, \xi]\right) \leq \Ha^{1}\left(\gamma_{\xi}'\right) \leq \frac{r}{2}+|z_{0}-\xi| \leq \frac{r}{2}+4r \leq 9\delta(z) < D_{0}\delta(z),
\end{equation*}
where the last inequality is trivial because $\tau$ is not too large. Therefore, $\gamma_{\xi}'$ is a $D_{0}$-non-tangential path from $y$ to $\xi$.

\medskip

This way, we have constructed a set $G \subset \partial W \cap B(y, 4\delta(y))$ such that $\mu(G) \geq \beta \delta(y)^{n}$ and such that we have non-tangential access from $y$ to every point in $G$. Let $G' = G \setminus \partial \Omega$. Each $q \in G'$ belongs to $\Omega$: indeed, $q$ is the endpoint of $\gamma_{q}$, and $\gamma_{q}\setminus\{q\} \subset \Omega \setminus W$, so $q \in \cl(\Omega)\setminus \partial \Omega = \Omega$. In particular, $G' \subset \cl(W)\cap\Omega$.

We may assume that $\mu(G') \geq (\beta/2)\delta(y)^{n}$; otherwise, $\mu(G \cap \partial \Omega) \geq (\beta/2)\delta(y)^{n}$ and taking $F = G \cap \partial \Omega \subset \Delta_{y}^{4}$ the proof is finished. By property (4) of NTP, for each $q \in G'$ there is a subset $F_{q} \subset \partial \Omega \cap B(q, N_{1}\delta(q))$ with $\sigma(F_{q}) \geq \theta_{1} \delta(q)^{n}$ such that $q$ has $D_{1}$-non-tangential access to $F_{q}$. By the Vitali covering theorem, there is a sequence $\{q_{i}\}_{i= 1}^{\infty} \subset G'$ such that
\begin{equation*}
    G' \subset \bigcup_{i = 1}^{\infty}B(q_{i}, 5N_{1}\delta(q_{i}))
\end{equation*}
and the balls $\{B(q_{i}, N_{1}\delta(q_{i}))\}_{i = 1}^{\infty}$ are pairwise disjoint. In particular, the sets $F_{q_{i}}$ are pairwise disjoint as well. Hence, the union $F = \cup_{i} F_{q_{i}}$ satisfies
\begin{equation*}
\begin{split}
    \sigma(F) = \sum_{i = 1}^{\infty} \sigma(F_{q_{i}}) &\geq \theta_{1}\sum_{i = 1}^{\infty}\delta(q_{i})^{n} \\
    & \gtrsim  \theta_{1}N_{1}^{-n}C_{1}^{-1}\sum_{i = 1}^{\infty}\mu(B(q_{i}, 5N_{1}\delta(q_{i})))
     \\
     &\geq \theta_{1}N_{1}^{-n}C_{1}^{-1}\mu(G') \\
     &\gtrsim  \theta_{1} N_{1}^{-n} C_{1}^{-1} \beta \delta(y)^{n}.
\end{split}
\end{equation*}

By definition, every $q_{i}$ has $D_{1}$-non-tangential access to $F_{q_{i}}$. Moreover, we have already seen that $y$ has non-tangential access to each $q_{i}$, since they are points of $G$. Joining the two paths and applying Lemma \ref{L:carrot curve union} gives $D$-non-tangential access from $y$ to $F$, where $D$ depends only on $D_{0}$ and $D_{1}$, and in turn $D_{0}$ depends only on $\tau$, $C_{1}$ and $n$. Finally, since $\delta(q_{i}) \leq 5\delta(y)$, we find $F \subset \Delta_{y}^{5(N_{1}+1)}$. This proves that $\Omega$ satisfies WLJ, with parameters that depend only on the parameters of the NTP and the $n$-ADR constant of $\partial \Omega$. \qed

\medskip

\noindent \emph{Proof of Claim 1.} Let $v \in S$ and $z \in T$. We have
\begin{equation*}
    \left|\proj_{P_{v}}(z) - y\right| \leq \left|\proj_{P_{v}}(z) - \proj_{P_{e}}(z)\right| + \left|\proj_{P_{e}}(z) - y\right|.
\end{equation*}
To bound the first term, we derive the following general inequality: for any $v_{1}, v_{2} \in \mathbb{S}^{n}$ and $z \in \R^{n+1}$,
\begin{equation}
\label{EQ:proj 1}
\begin{split}
\bigl|\proj_{P_{v_1}}(z) - \proj_{P_{v_2}}(z)\bigr|
  &= \bigl|v_1\bigl(v_1\cdot(z-y)\bigr) - v_2\bigl(v_2\cdot(z-y)\bigr)\bigr| \\
  &\leq \bigl|(v_1 - v_2)\bigl(v_1\cdot(z-y)\bigr)\bigr|
      + \bigl|v_2\bigl((v_1 - v_2)\cdot(z-y)\bigr)\bigr| \\
  &\leq 2\,|v_1 - v_2|\,|z-y| \\
  &\leq 2\,\angle(v_1, v_2)\,|z-y|.
\end{split}
\end{equation}
Therefore, we have $\left|\proj_{P_{v}}(z) - \proj_{P_{e}}(z)\right| \leq 2 (\tau / 3)(4r) < 3\tau r$. To bound the second term, we express a general point $z \in T$ as a convex combination $z = \lambda (y + a_{0}) +(1-\lambda)(x + a_{1})$, where $(y + a_{0}) \in B_{0}$, $(x+a_{1}) \in B_{1}$ and $\lambda \in [0,1]$, and apply elementary bounds. We obtain $\left|y - \proj_{P_{e}}(z)\right| \leq 2\tau r$, which proves the claim.

\medskip

\noindent \emph{Proof of Claim 2.} Let $f: \R^{n+1} \times \R^{n+1} \times \R \to \R^{n+1}$ be defined by
\begin{equation*}
    f(\xi, v, t) = \xi - (1-t)\big((\xi - y) \cdot v\big)v,
\end{equation*}
which is a continuous function. For every $v \in \mathbb{S}^{n}$ we have $\proj_{P_{v}}(\xi) = \xi - ((\xi - y) \cdot v)v$, and therefore
\begin{equation*}
    f(\xi, v, t) = \proj_{P_{v}}(\xi)(1-t) + \xi t = \gamma_{\xi, v}(t) \quad \text{for all } (\xi, v, t) \in \Lambda \times S \times [0,1].
\end{equation*}
By definition, a pair $(\xi, v) \in \Lambda \times S$ is not in $\mathcal{P}$ if and only if there is some $t \in [0,1)$ such that $f(\xi, v, t) \notin \Omega \setminus W$, that is, $f(\xi, v, t) \in \Omega^{c} \cup W$. Therefore, we may decompose
\begin{equation*}
    (\Lambda \times S) \setminus \mathcal{P} = A_{1} \cup A_{2},
\end{equation*}
where
\begin{equation*}
    \begin{split}
    A_{1} &= \{(\xi, v) \in \Lambda \times S : \text{there is some } t \in [0,1) \text{ s.t. } f(\xi, v, t) \in \Omega^{c}\}, \\
    A_{2} &= \{(\xi, v) \in \Lambda \times S : \text{there is some } t \in [0,1) \text{ s.t. } f(\xi, v, t) \in W\}.
    \end{split}
\end{equation*}
Thus, it is enough to show that $A_{1}$ and $A_{2}$ are Borel. Let $\Pi_{1,2}: \R^{n+1} \times \R^{n+1} \times \R \to \R^{n+1} \times \R^{n+1}$ be the projection onto the first two variables, which is continuous. The set $\Lambda = \partial W \cap T$ is compact, because $\partial W$ is closed and $T$ is the convex hull of a compact set, and $S$ is compact as well. Hence, writing $I_{k} = [0, 1 - 2^{-k}]$ for $k \geq 1$, the sets
\begin{equation*}
    K_{k} = \Lambda \times S \times I_{k}
\end{equation*}
are compact, and $\Lambda \times S \times [0,1) = \bigcup_{k \geq 1} K_{k}$.

Firstly, since $\Omega^{c}$ is closed and $f$ is continuous, $f^{-1}(\Omega^{c}) \cap K_{k}$ is a closed subset of $K_{k}$, and thus it is compact. Since $\Pi_{1,2}$ is continuous, its image under $\Pi_{1,2}$ is compact too, and we may write
\begin{equation*}
    A_{1} = \bigcup_{k \geq 1} \Pi_{1,2}\left(f^{-1}(\Omega^{c}) \cap K_{k}\right),
\end{equation*}
which is a countable union of compact sets, hence Borel. Secondly, we write $W = \bigcup_{j \geq 1} W_{j}$ as a countable union of compact sets, for instance $W_{j} = \{x \in W : |x| \leq j, \ \dist(x, W^{c}) \geq 1/j\}$. For each $j, k \geq 1$ the set $f^{-1}(W_{j}) \cap K_{k}$ is compact, and so is its image under $\Pi_{1,2}$. Therefore,
\begin{equation*}
    A_{2} = \bigcup_{j, k \geq 1} \Pi_{1,2}\left(f^{-1}(W_{j}) \cap K_{k}\right)
\end{equation*}
is a countable union of compact sets, so it is Borel. Hence $\mathcal{P} = (\Lambda \times S) \setminus (A_{1} \cup A_{2})$ is Borel, which proves the claim.

\medskip

\noindent \emph{Proof of Claim 6.} Denote $h_{\xi, v} = |\xi - \proj_{P_{v}}(\xi)|$ (so that $h_{\xi} = h_{\xi, v_{\xi}}$). Since $y \in P_{v}$, we have $h_{\xi, v} = \dist(\xi, P_{v}) = |(\xi - y)\cdot v|$, and in particular $h_{\xi, v} \leq |\xi - y| \leq 4r$ for every $v \in S$. First of all,
\begin{equation*}
    |z_{\xi, v} - \xi| = |w - \xi| \leq |\xi - \zeta| + r(B_{2}) \leq \left(1 + \sin(\varphi_{\xi}/2)\right)h_{\xi} \leq \left(1 + \tau/6\right)h_{\xi}.
\end{equation*}
Moreover, since $z_{\xi, v} \in B_{3} \subset B_{2}$ and $u(z_{\xi, v}) = v$, Eq. \eqref{EQ:angle 1} gives $\angle(v_{\xi}, v) \leq \varphi_{\xi} < \tau/3$, so
\begin{equation*}
    h_{\xi} - h_{\xi, v} \leq |(\xi - y)\cdot(v_{\xi} - v)| \leq |\xi - y|\,\angle(v_{\xi}, v) < \frac{4}{3}\tau r.
\end{equation*}
Combining both estimates,
\begin{equation*}
    |\xi - z_{\xi, v}| - h_{\xi, v} \leq \frac{\tau}{6}h_{\xi} + (h_{\xi} - h_{\xi, v}) < \frac{2}{3}\tau r + \frac{4}{3}\tau r = 2\tau r.
\end{equation*}
Now, if $|\xi - z_{\xi, v}| - h_{\xi, v} > 0$, then, since $z_{\xi, v}$ and $\proj_{P_{v}}(\xi)$ lie on the same ray from $\xi$, we have $|z_{\xi, v} - \proj_{P_{v}}(\xi)| = |\xi - z_{\xi, v}| - h_{\xi, v} < 2\tau r$. Hence, by Claim 1,
\begin{equation*}
    |z_{\xi, v} - y| \leq |z_{\xi, v} - \proj_{P_{v}}(\xi)| + |\proj_{P_{v}}(\xi) - y| < 7\tau r < \frac{r}{2},
\end{equation*}
since $\tau < 1/14$, which proves the claim.

\Needspace{5\baselineskip}
\section{Very weak local John implies NTP}
\label{SEC:part2}

In this section we will prove the following result.

\begin{theorem}
\label{THM:thm 2}
    Let $E \subset \R^{n+1}$ be an $n$-UR set, and $\Omega_{0} = \R^{n+1}\setminus E$. If $\Omega_{0}$ satisfies VWLJ, then it satisfies NTP (with parameters that depend only on the $n$-UR and $n$-ADR constants of $E$ and the parameters of VWLJ).
\end{theorem}

This is slightly stronger than we require. Indeed, let $\Omega \subset \R^{n+1}$ be an open set with $n$-uniformly rectifiable boundary, and denote $E = \partial \Omega$. If $\Omega$ satisfies VWLJ, then trivially $\Omega_{0} = \R^{n+1}\setminus E$ does as well, and using the previous theorem we obtain an NTP for $\Omega_{0}$. But the latter is automatically also an NTP for $\Omega$. Therefore, together with Theorem \ref{THM:thm 1}, this completes the proof of the \hyperref[THM:MAIN]{Main Theorem}.

This formulation highlights a relevant property: if $E$ is $n$-UR and there is one open set with boundary $E$ that satisfies VWLJ, then every open set $\Omega \subset \R^{n+1}$ with $\partial \Omega = E$ satisfies NTP and WLJ.

\subsection{Preliminaries}
\label{SEC:preliminaries}

This section introduces the necessary machinery, namely that of dyadic lattices for $n$-ADR sets and the bilateral version of the Corona decomposition for $n$-UR sets. Throughout, we denote by $C$ the $n$-ADR constant, as in Eq. \eqref{EQ:ADR}.

\subsubsection{Dyadic lattice and trees}

A proof of the lemma below (the existence of the dyadic lattice) can be found in \cite{GD}, for example.

\begin{lemma}\label{L:dyadic lattice}\textbf{\emph{(Dyadic lattice).}} Let $E$ be an $n$-ADR set and $\sigma = \Ha^{n}|_{E}$. Then, for each $j \in \Z$ there exists a family $\D_{\sigma, j}$ of Borel subsets of $E$ such that:
\begin{enumerate}[label=(\alph*)]
    \item Each $\D_{\sigma, j}$ is a partition of $E$, i.e., $E = \cup_{Q \in \D_{\sigma, j}} Q$ and $Q \cap Q' = \varnothing$ whenever $Q, Q' \in \D_{\sigma, j}$ and $Q \neq Q'$.
    \item If $Q \in \D_{\sigma, j}$ and $Q' \in \D_{\sigma, k}$ with $k \leq j$, then either $Q \subset Q'$ or $Q \cap Q' = \varnothing$.
\end{enumerate}
For $Q \in \D_{\sigma, j}$, we denote $\ell(Q) = 2^{-j}$.
\begin{enumerate}[label=(\alph*), start = 3]
    \item For every $Q \in \D_{\sigma, j}$ we have $\ell(Q) \lesssim \diam(Q) \leq \ell(Q)$.
    \item There exists $C' > 0$ such that for all $j \in \Z$, $Q \in \D_{\sigma, j}$ and $0 < s < 1$,
    \begin{equation}
    \label{EQ:thin boundary}
    \begin{split}
        &\sigma\left(\left\{x \in Q:\dist(x,  E\setminus Q)\leq s \ell(Q)\right\}\right)\\
    & \quad \quad \quad \quad \quad \quad  +  \sigma\left(\left\{x \in E\setminus Q:\dist(x,  Q)\leq s \ell(Q)\right\}\right) < C' s^{1/C'}\sigma(Q).
    \end{split}
    \end{equation}
\end{enumerate}
The comparability constant of point (c) and the constant $C'$ of point (d) are uniform in $j$ and $Q$, and depend only on the $n$-ADR constant of $E$.
\end{lemma}

\begin{remark}
    \label{R:dyadic lattice}
Some remarks about the previous lemma are in order.

\begin{itemize}
    \item We set $\D_{\sigma} = \cup_{j \in \Z}\D_{\sigma, j}$. In case $\diam(E) < \infty$, the families $\D_{\sigma, j}$ are only defined if $j \geq j_{0}$ for some $j_{0}$ such that $2^{-j_{0}}\approx \diam(E)$, and the same properties as above hold for $\D_{\sigma} = \cup_{j \geq j_{0}} \D_{\sigma, j}$.
        \item From point (d) of Lemma \ref{L:dyadic lattice}, it follows that there is some uniform $\kappa > 0$ (depending only on the $n$-ADR constant of $E$) such that every $Q$ has a point $\xi_{Q} \in Q$ (which we call the \emph{center of $Q$}) that satisfies
    \begin{equation*}
        \dist(\xi_{Q}, E\setminus Q) > \kappa \ell(Q).
    \end{equation*}
    We denote
    \begin{equation*}
        B_{Q} = B(\xi_{Q}, \ell(Q))\quad \text{and}\quad \Delta_{Q} = E \cap B_{Q}.
    \end{equation*}
    Therefore,
    \begin{equation}
    \label{EQ:kappa}
        \Delta(\xi_{Q}, \kappa \ell(Q)) \subset Q \subset \Delta_{Q},
    \end{equation}
    and so $\sigma(Q) \approx \ell(Q)^{n}$.
\end{itemize}

Let $Q \in \D_{\sigma, j}$.
\begin{itemize}
    \item  We denote by $P(Q)$ its dyadic parent, that is, the unique cube in $\D_{\sigma, j-1}$ which contains $Q$ as a subset.
    \item We denote by $\Child(Q)$ its dyadic children, that is, the set of cubes $Q' \in \D_{\sigma, j+1}$ such that $P(Q') = Q$. \item We denote by $\Sib(Q) = \Child(P(Q))$ the dyadic siblings of $Q$ (note $Q \in \Sib(Q)$). 
\end{itemize}
\end{remark}

\begin{definition}\textbf{(Coherency, maximal and minimal cubes, tree, subtree).}
\label{D:coherency}
    Let $T \subset \D_{\sigma}$ be a collection of dyadic cubes. We say that $T$ is \emph{coherent} if the following conditions hold:
    \begin{enumerate}
        \item $T$ contains a unique maximal element $Q(T)$, called the \emph{maximal cube of $T$}, which contains all other elements of $T$ as subsets.
        \item If $Q$ belongs to $T$, and if $Q \subset Q' \subset Q(T)$, then $Q'$ also belongs to $T$.
        \item Given a cube $Q \in T$, either all of its dyadic children belong to $T$, or none do. The cubes $Q \in T$ none of whose dyadic children belong to $T$ are called \emph{minimal cubes of $T$}.
    \end{enumerate}
Any coherent collection $T \subset \D_{\sigma}$ is called a \emph{tree}. Given a tree $T$, we may call a coherent subcollection $S \subset T$ a \emph{subtree of $T$}, although $S$ is also a tree in its own right.
\end{definition}

\begin{definition}\textbf{(Boundary of a tree).} \label{D:boundary}
Let $T$ be a tree. We define the boundary of $T$ as
\begin{equation*}
\begin{split}
    \partial T = \{Q(T)\} \cup \{Q \in T\ :\ & \text{there is $Q' \in \D_{\sigma}\setminus T$ such that} \\
    &\text{$\ell(Q') = \ell(Q)/2$ and $\dist(Q, Q') < 7\ell(Q)$}\}.
\end{split}
\end{equation*}
\end{definition}

\begin{lemma}
\label{L:boundary of a tree}
Let $T$ be a tree. Then, $\partial T$ satisfies a Carleson packing condition: for any $R \in \D_{\sigma}$,
\begin{equation*}
    \sum_{\substack{Q \subset R\\ Q \in \partial T}} \sigma(Q) \lesssim \sigma(R),
\end{equation*}
with comparability constant that depends only on the $n$-ADR constant of $E$.
\end{lemma}

\proof It is enough to show it for $R \in T$. Indeed, assuming $R \cap Q(T) \neq \varnothing$ (otherwise the bound is trivial), either $Q(T) \subset R$ or $R \subset Q(T)$. In the first case, it is enough to prove the bound for $Q(T)$ itself. In the second case, either $R \in T$ or $R$ lies strictly below a minimal cube, in which case the sum is empty.

So, let $R \in T$, and let $Q \in \partial T$ with $Q \subset R$. If $Q = Q(T)$, then $Q(T) \subset R \subset Q(T)$, so $R = Q(T)$ and this term contributes only $\sigma(R)$ to the sum. Hence, we may assume $Q \neq Q(T)$. Then, by definition of $\partial T$, one may choose one cube $P_{Q} \in \D_{\sigma}\setminus T$ such that $\dist(Q, P_{Q}) < 7 \ell(Q)$ and $\ell(P_{Q}) = \ell(Q)/2$. For those cubes such that $P_{Q} \subset Q(T)$, if we denote by $m(T)$ the set of minimal cubes of $T$, then there is some $R_{Q} \in m(T)$ such that $P_{Q} \subsetneq R_{Q}$. Furthermore, it holds that
\begin{equation}
\label{EQ:Q and RQ}
    \ell(Q) = 2\ell(P_{Q}) \leq \ell(R_{Q}),
\end{equation}
and by minimality of $R_{Q}$,
\begin{equation}
\label{EQ:Q RQ}
    \text{either } Q = R_{Q}\text{, or }Q \cap R_{Q} = \varnothing.
\end{equation}
Let $\mathcal{I}_{0}$ denote the collection of all relevant cubes: $Q \in \partial T$ with $Q \subset R$ and $Q \neq Q(T)$. We partition them into the following classes:
\begin{equation*}
    \begin{split}
        \mathcal{I}_{1} &= \left\{Q \in \mathcal{I}_{0}:P_{Q} \subset Q(T),\  \ell(R_{Q}) \leq \ell(R)\right\},\\
        \mathcal{I}_{2} &= \left\{Q \in \mathcal{I}_{0}:P_{Q} \subset Q(T),\  \ell(R_{Q}) > \ell(R)\right\},\\
        \mathcal{I}_{3} &= \left\{Q \in \mathcal{I}_{0}:P_{Q} \not\subset Q(T)\right\}.
    \end{split}
\end{equation*}

We begin by bounding the contributions from $\mathcal{I}_{1}$. Using that $Q \subset R$ and $P_{Q} \subset R_{Q}$, we find
\begin{equation*}
\begin{split}
    \dist(R, R_{Q}) \leq \dist(Q, P_{Q}) < 7\ell(Q), 
\end{split}
\end{equation*}
hence $R_{Q} \subset B(\xi_{R}, 9\ell(R))$. Then, we let
\begin{equation*}
    \mathcal{J} = \left\{R' \in m(T):R' \subset B(\xi_{R}, 9\ell(R))\right\}.
\end{equation*}
Since the cubes of $m(T)$ are disjoint, we have
\begin{equation*}
    \sum_{R' \in \mathcal{J}}\sigma(R') \leq \sigma(B(\xi_{R}, 9\ell(R))) \lesssim \sigma(R),
\end{equation*}
by $n$-ADR of $E$. For each $Q \in \mathcal{I}_{1}$, we have just shown that $R_{Q} \in \mathcal{J}$. So, for each $R' \in \mathcal{J}$, we define
\begin{equation*}
    \mathcal{I}_{1}(R') = \{Q \in \mathcal{I}_{1}:R_{Q} = R'\},
\end{equation*}
which may be empty in some cases. Furthermore, for each integer $k \geq -3$ we consider the subcollection of those cubes with $\ell(Q) = 2^{-(k+3)}\ell(R')$, i.e.,
\begin{equation*}
    \mathcal{I}_{1}^{(k)}(R') = \left\{Q \in \mathcal{I}_{1}(R') : \ell(Q) = 2^{-(k+3)}\ell(R')\right\}.
\end{equation*}
For $-3 \leq k \leq 0$, which corresponds to cubes $Q \in \mathcal{I}_{1}(R')$ with $2^{-3}\ell(R') \leq \ell(Q) \leq \ell(R')$, notice that for every $x \in Q$ we have $\dist(x, R') \leq \dist(x, P_{Q}) < 8\ell(Q) \leq 8\ell(R')$, so $Q \subset B(\xi_{R'}, 9\ell(R'))$. Since the cubes of each generation are disjoint, these four generations contribute at most $4\sigma(B(\xi_{R'}, 9\ell(R'))) \lesssim \sigma(R')$. So, we assume that $k > 0$. First, by Eq. \eqref{EQ:Q RQ} we know that every $Q \in \mathcal{I}_{1}^{(k)}(R')$ is either $R'$ itself, or $Q \cap R' = \varnothing$. Since $\ell(Q) < \ell(R')$, the second option must hold. For such cubes $Q$, on one hand we have $Q \subset E \setminus R'$, and on the other hand, given any $x \in Q$ we have
\begin{equation*}
\begin{split}
    \dist(x, R') \leq \dist(x, P_{Q})  \leq \diam(Q) + \dist(Q, P_{Q})&\\
     < \ell(Q) +7 \ell(Q)& = 2^{-k}\ell(R').
\end{split}
\end{equation*}
Moreover, since all cubes in $\mathcal{I}_{1}^{(k)}(R')$ belong to the same generation, they are pairwise disjoint, so
\begin{equation*}
    \sum_{Q \in \mathcal{I}_{1}^{(k)}(R')} \sigma(Q) \leq \sigma\left(\left\{x \in E \setminus R':\dist(x, R') < 2^{-k}\ell(R')\right\}\right) < C'2^{-k/C'}\sigma(R'),
\end{equation*}
by Eq. \eqref{EQ:thin boundary}. Finally, we find
\begin{equation*}
\begin{split}
    \sum_{Q \in \mathcal{I}_{1}} \sigma(Q) & =\sum_{R' \in \mathcal{J}}\sum_{k = -3}^{\infty} \sum_{Q \in \mathcal{I}_{1}^{(k)}(R')} \sigma(Q)\\
    & \leq \sum_{\substack{R' \in \mathcal{J}}}\left(4\sigma(B(\xi_{R'}, 9\ell(R')))+C'\sigma(R')\sum_{k = 1}^{\infty} 2^{-k/C'}\right)  \lesssim \sum_{R' \in \mathcal{J}}\sigma(R') \lesssim \sigma(R).
\end{split}
\end{equation*}

Next, we bound the contribution from $\mathcal{I}_{2}$. Notice that for each $Q \in \mathcal{I}_{2}$, we have $R_{Q} \cap R = \varnothing$, otherwise $R \subsetneq R_{Q}$, contradicting the minimality of $R_{Q}$. Then, on one hand we have $Q \subset R$, while on the other hand for any $x \in Q$ we have
\begin{equation}
\label{EQ:Q RQ 3}
\begin{split}
    \dist(x, E \setminus R) \leq \dist(x, R_{Q}) \leq \dist(x, P_{Q}) \leq \diam(Q) + \dist(Q, P_{Q})\\
    < \ell(Q) + 7\ell(Q)& = 8\ell(Q).
\end{split}
\end{equation}
Similarly as before, if we define
\begin{equation*}
    \mathcal{I}_{2}^{(k)} = \left\{Q \in \mathcal{I}_{2}:\ell(Q) = 2^{-(k+3)}\ell(R)\right\}
\end{equation*}
for each $k > 0$, then
\begin{equation*}
    \sum_{Q \in \mathcal{I}_{2}^{(k)}} \sigma(Q) \leq \sigma\left(\left\{x \in R:\dist(x, E \setminus R) < 2^{-k}\ell(R)\right\}\right) < C'2^{-k/C'}\sigma(R),
\end{equation*}
by Eq. \eqref{EQ:thin boundary}. Summing over generations in an analogous way as with $\mathcal{I}_{1}$, we obtain the desired bound.

Finally, for cubes $Q \in \mathcal{I}_{3}$, notice that since $\ell(P_{Q}) < \ell(Q(T))$ and $P_{Q}\not\subset Q(T)$, we must have $P_{Q} \cap Q(T) = \varnothing$. In particular, $P_{Q}\cap R = \varnothing$. Then, for any $Q \in \mathcal{I}_{3}$, on one hand we have $Q \subset R$, while on the other hand for every $x \in Q$ we have
\begin{equation*}
\begin{split}
    \dist(x, E \setminus R) \leq \dist(x, P_{Q}) \leq \diam(Q) + \dist(Q, P_{Q})\\
    < \ell(Q) + 7\ell(Q)& = 8\ell(Q),
\end{split}
\end{equation*}
exactly as before. Hence, we obtain the desired bound just as for $\mathcal{I}_{2}$, and the lemma is proven. \qed

\medskip

We will require the following discretized version of the very weak local John condition.

\begin{definition}\label{D:dyadic formulation}\textbf{(Discretized VWLJ).} Let $\Omega$ be an open set with $n$-ADR boundary $E = \partial \Omega$. We set $\sigma = \Ha^{n}|_{E}$ and let $\D_{\sigma}$ be the dyadic lattice as in Lemma \ref{L:dyadic lattice}. Given $D > 2$, $\theta > 0$, we say $\Omega$ satisfies the $(D, \theta)$-\emph{discretized VWLJ} if for every cube $Q \in \D_{\sigma}$, there is a Borel set $F \subset Q$ with $\sigma(F) \geq \theta \sigma(Q)$ and a $D^{-1}$-corkscrew point of $\Omega \cap B_{Q}$ which has $D$-non-tangential access to $F$.
\end{definition}

\begin{lemma}\label{L:dyadic formulation} The $(D_{0}, \theta_{0})$-very weak local John condition (as in Definition \ref{D:VWLJ}) implies the $(D, \theta)$-discretized very weak local John condition (as in Definition \ref{D:dyadic formulation}). The new constants $D, \theta$ depend only on the original parameters $D_{0}, \theta_{0}$, together with the $n$-ADR constant of $\partial \Omega$.
\end{lemma}

\proof By Eq. \eqref{EQ:kappa}, we know $\Delta(\xi_{Q}, \kappa \ell(Q)) \subset Q$. Hence, applying VWLJ as in Definition \ref{D:VWLJ} to the ball $B(\xi_{Q}, \kappa \ell(Q))$, we find a $(\kappa D_{0}^{-1})$-corkscrew point $z$ of $\Omega \cap B_{Q}$ and a subset $F \subset \Delta(\xi_{Q}, \kappa \ell(Q)) \subset Q$ with
\begin{equation*}
    \sigma(F) \geq \theta_{0} \sigma(\Delta(\xi_{Q}, \kappa \ell(Q))) \geq \theta_{0} C^{-1}\kappa^{n}\ell(Q)^{n} \geq \theta_{0} \kappa^{n} C^{-2}\sigma(Q),
\end{equation*}
such that $z$ has $D_{0}$-non-tangential access to $F$. This proves the lemma. Notice that the new constants $D$ and $\theta$ depend only on the original $D_{0}$, $\theta_{0}$, $C$ and on $\kappa$, which in turn depends only on $C$. \qed

\subsubsection{Bilateral Corona decomposition}

Next, we present the bilateral version of the David--Semmes ``Corona decomposition'' of an $n$-UR set. A proof of this can be found in \cite{HMM}. 

\begin{lemma}\label{L:bilateral corona decomposition}\textbf{\emph{(Bilateral version of the Corona decomposition of an $n$-UR set).}} Let $E \subset \R^{n+1}$ be an $n$-UR set and $\sigma = \Ha^{n}|_{E}$. Then, given positive constants $0 < \eta < 1$ and $K > 1$, there is a disjoint decomposition $\D_{\sigma} = \G\cup \B$, satisfying the following properties:

\begin{enumerate}[label=(\alph*)]
    \item The ``Good'' collection $\G$ is further divided into a collection $\F$ of disjoint trees (see Definition \ref{D:coherency}).
    \item The ``Bad'' cubes as well as the maximal cubes $Q(T)$ of trees $T \in \F$ satisfy a Carleson packing condition: for every $R \in \D_{\sigma}$,
    \begin{equation*}
        \sum_{\substack{Q \in \B \\ Q \subset R}}\sigma(Q) + \sum_{\substack{T \in \F \\Q(T) \subset R}} \sigma(Q(T)) \lesssim \sigma(R).
    \end{equation*}
    \item For each $T \in \F$ there is an $n$-plane $P_{T}$ such that for every $Q \in T$,
    \begin{equation}
    \label{EQ:plane approx}
        \sup_{\xi \in \Delta_{Q}^{\ast}} \dist(\xi, P_{T,Q}) + \sup_{x \in B_{Q}^{\ast}\cap P_{T, Q}} \dist(x, E) \leq \eta \ell(Q),
    \end{equation}
    where $P_{T,Q}$ is the $n$-plane parallel to $P_{T}$ which contains $\xi_{Q}$, $B_{Q}^{\ast} = B(\xi_{Q}, K\ell(Q))$ and $\Delta_{Q}^{\ast} = E \cap B_{Q}^{\ast}$.
\end{enumerate}
    
\end{lemma}

We refer to Eq. \eqref{EQ:plane approx} (and point (c) in general) as the bilateral plane approximation. The usual formulation of the latter is in terms of a Lipschitz graph $\Gamma_{T}$ with small Lipschitz constant, say $\Lip(\Gamma_{T}) < \eta$, which approximates well every cube in a tree $T$, i.e., which replaces $P_{T, Q}$ in Eq. \eqref{EQ:plane approx}. Choosing the parameter $\eta$ small enough (with respect to $K$, also), we easily obtain the approximation in terms of $n$-planes that appears in the statement. This is not crucial for the proof (in the sense that everything would work analogously using the Lipschitz graph), but it allows for cleaner arguments.

Once $\eta$ and $K$ are fixed, we refer to the Carleson packing constant of point (b) as the $n$-UR constant of $E$.

\subsection{Regions associated to cubes in a tree}
\label{SEC:regions}

We begin the proof of Theorem \ref{THM:thm 2}; let $E \subset \R^{n+1}$ be an $n$-UR set, and denote $\Omega_{0} = \R^{n+1}\setminus E$.

For the rest of the paper, we fix parameters $D > 2$ and $\theta > 0$, and assume that $\Omega_{0}$ satisfies the $(D, \theta)$-discretized very weak local John condition of Definition \ref{D:dyadic formulation} (Lemma \ref{L:dyadic formulation} guarantees that the latter is implied by the original VWLJ of Definition \ref{D:VWLJ}), which we will refer to simply as VWLJ. However, we will not make use of that assumption until Section \ref{SEC:stopping time}. From now on, to ease the notation, given a ball $B$ centered at $E = \partial \Omega_{0}$, a corkscrew point of $\Omega_{0} \cap B$ will be simply called a corkscrew point of $B$.

We fix parameters $\eta > 0$ and $K >1$, and let $\F$ be the collection of trees given by the bilateral version of the Corona decomposition of $E$ (Lemma \ref{L:bilateral corona decomposition}). For our purposes, it will be enough to choose $\eta$ and $K$ satisfying
\begin{equation}
\label{EQ:parameters}
        \eta < (6D)^{-1},\quad K > \max\{14, 6D\}.
\end{equation}

For every tree $T$ of $\F$, we let $\nu_{T}$ denote a unit normal vector of $P_{T}$, which will be considered fixed for each tree from now on.

\medskip

To start with, we provide some simple auxiliary definitions.

\begin{definition}\textbf{(Sides of $Q$, strip $N_{Q}$).}
\label{D:sides}
    Let $T \in \F$ and $Q\in T$. We say that a point $x \in B_{Q}^{\ast}$ \emph{lies on the $+$ or $-$ side of $Q$} (corresponding to the $\pm$ sign below) if
    \begin{equation*}
        \pm (x - \xi_{Q})\cdot \nu_{T} \geq 2\eta \ell(Q).
    \end{equation*}
    We also let
    \begin{equation*}
    \begin{split}
        N_{Q} = B_{Q}^{\ast} \cap P_{T, Q}(2\eta \ell(Q))& = \{x \in B_{Q}^{\ast}:\dist(x, P_{T, Q}) \leq 2\eta \ell(Q)\}\\
        & = \{x \in B_{Q}^{\ast}:|(x - \xi_{Q})\cdot \nu_{T}| \leq 2\eta \ell(Q)\}
    \end{split}
    \end{equation*}
    be the closed strip of width $4\eta \ell(Q)$ around $P_{T, Q}$.
\end{definition}

\begin{remark}
\label{R:ljp}
    By the bilateral plane approximation of Eq. \eqref{EQ:plane approx}, we have $\Delta_{Q}^{\ast} \subset B_{Q}^{\ast} \cap P_{T, Q}(\eta \ell(Q))$, so the points of $\Delta_{Q}^{\ast}$ do not lie on either side of $Q$. In contrast, let $z$ be a $D^{-1}$-corkscrew point of $B_{Q}$. Then $z$ necessarily lies on either the $+$ or $-$ side of $Q$. Indeed, by the bilateral plane approximation of Eq. \eqref{EQ:plane approx} again, there exists some $\xi \in \Delta_{Q}^{\ast}$ such that $|\xi - \proj_{P_{T, Q}}(z)| \leq \eta\ell(Q)$. Then, if $z \in N_{Q}$, we would obtain that 
    \begin{equation*}
        |\xi - z| \leq 3\eta \ell(Q) < D^{-1} \ell(Q)
    \end{equation*}
    by our choice of $\eta$ (see Eq. \eqref{EQ:parameters}). This contradicts the assumption that $z$ is a corkscrew point.
\end{remark}

Given $T \in \F$ and $Q\in T$, we define
\begin{equation*}
    W_{Q}^{\pm} = \left\{x \in \R^{n+1}: |x - \xi_{Q}| < 6\ell(Q),\ \pm (x - \xi_{Q})\cdot \nu_{T} > \ell(Q)\right\}.
\end{equation*}
These regions are open, convex, and contained in $\Omega_{0}$ due to the bilateral plane approximation of Eq. \eqref{EQ:plane approx} (and because $K > 7$). In fact, for every point $x \in W_{Q}^{\pm}$,
\begin{equation}
\label{EQ:diameter WQ}
        2^{-1}\ell(Q) < (1-\eta)\ell(Q) \leq \delta(x)\leq \dist(x, Q) \leq 6\ell(Q).
\end{equation}
 We also define the points
\begin{equation*}
    z_{Q}^{\pm} = \xi_{Q} \pm 2\ell(Q)\nu_{T},
\end{equation*}
which belong to $W_{Q}^{\pm}$. Then, for any subtree $S \subset T$, we consider
\begin{equation*}
    \Omega_{S}^{\pm} = \bigcup_{Q \in S}W_{Q}^{\pm}.
\end{equation*}

\begin{lemma}
\label{L:boundary}
    Let $T \in \F$ and $S$ be a subtree of $T$. If $Q \in S \setminus \partial S$, then $\cl\left(W_{Q}^{\pm}\right) \subset \Omega_{S}^{\pm}$.
\end{lemma}

\proof For simplicity, we will prove it only for the $+$ side; the proof for the $-$ side is analogous. To begin with, observe that all the minimal cubes of $S$ and the maximal cube $Q(S)$ belong to $\partial S$. Hence, if $Q \in S\setminus \partial S$, then the dyadic parent of $Q$ and all the dyadic children of $Q$ belong to $S$. So, let $Q \in S\setminus \partial S$ and take a point $x \in \cl\left(W_{Q}^{+}\right)$. 

\medskip

\noindent \emph{Case 1.} $(x - \xi_{Q})\cdot \nu_{T} > 2(1+\eta)\ell(Q)$.

\medskip

Since $Q \subset P(Q)$, by Eq. \eqref{EQ:plane approx} we know that $|(\xi_{P(Q)} - \xi_{Q})\cdot \nu_{T}| \leq \eta \ell(P(Q)) = 2\eta \ell(Q)$. Therefore, in this case we have
\begin{equation*}
\begin{split}
    (x - \xi_{P(Q)})\cdot \nu_{T} &= (x - \xi_{Q})\cdot \nu_{T} - (\xi_{P(Q)} - \xi_{Q})\cdot \nu_{T} > 2\ell(Q) = \ell(P(Q)).
\end{split}
\end{equation*}
Moreover,
\begin{equation*}
    |x - \xi_{P(Q)}| \leq |x - \xi_{Q}| + |\xi_{Q} - \xi_{P(Q)}| \leq 6\ell(Q) + \ell(P(Q)) = 4\ell(P(Q)) < 6\ell(P(Q)),
\end{equation*}
so $x \in W_{P(Q)}^{+}$.

\medskip

\noindent \emph{Case 2.} $\ell(Q) \leq (x - \xi_{Q})\cdot \nu_{T} \leq 2(1+\eta)\ell(Q)$.

\medskip

Now, we let $p_{x} = \proj_{P_{T, Q}}(x)$. Since $P_{T, Q}$ contains $\xi_{Q}$, we have $|p_{x} - \xi_{Q}| \leq |x - \xi_{Q}| \leq 6\ell(Q)$, so $p_{x} \in P_{T, Q} \cap B_{Q}^{\ast}$. Then, using Eq. \eqref{EQ:plane approx} we take $\xi_{x} \in \Delta_{Q}^{\ast}$ such that $|p_{x} - \xi_{x}| \leq \eta \ell(Q)$, and we let $Q_{x} \in \D_{\sigma}$ be the unique dyadic cube such that $\xi_{x} \in Q_{x}$ and $\ell(Q_{x}) = \ell(Q)/2$. We claim that $Q_{x} \in S$. Indeed,
\begin{equation*}
\begin{split}
    \dist(Q_{x}, Q) &\leq |\xi_{x} - p_{x}| + |p_{x} - \xi_{Q}| \\
    & \leq \eta \ell(Q) + 6\ell(Q) < 7\ell(Q),
\end{split}
\end{equation*}
so if $Q_{x} \notin S$, then $Q \in \partial S$, a contradiction. Moreover, clearly $Q_{x} \subset \Delta_{Q}^{\ast}$, so using Eq. \eqref{EQ:plane approx} again for $\xi_{Q_{x}}$, the center of $Q_{x}$, we obtain
\begin{equation*}
\begin{split}
    (x - \xi_{Q_{x}})\cdot \nu_{T} & = (x - \xi_{Q})\cdot \nu_{T}  -(\xi_{Q_{x}}-\xi_{Q})\cdot \nu_{T} \\
    & \geq \ell(Q) - \eta \ell(Q) \\
    & = 2(1-\eta)\ell(Q_{x}) > \ell(Q_{x}).
\end{split}
\end{equation*}
On the other hand, using that $|x - p_{x}| = |(x - \xi_{Q})\cdot \nu_{T}| \leq 2(1+\eta)\ell(Q)$, we obtain
\begin{equation*}
\begin{split}
    |x - \xi_{Q_{x}}| &\leq |x - p_{x}| + |p_{x} - \xi_{x}| + \ell(Q_{x}) \\
    &\leq 2(1+\eta)\ell(Q) + \eta \ell(Q) + \ell(Q_{x}) = (5+6\eta)\ell(Q_{x}) < 6\ell(Q_{x}),
\end{split}
\end{equation*}
since $\eta < 1/6$. Hence, $x \in W_{Q_{x}}^{+}$.

\medskip

In both cases, $x \in W_{Q'}^{+}$ for some $Q' \in S$, hence $x \in \Omega_{S}^{+}$. This finishes the proof. \qed

\subsection{Inheritance of non-tangential paths}
\label{SEC:inheritance}

Recall that $Q(S)$ is the maximal cube of a subtree $S$ (see Definition \ref{D:coherency}), and that any $D^{-1}$-corkscrew point of $B_{Q(S)}$ lies on either the $+$ or the $-$ side of $Q(S)$ (see Remark \ref{R:ljp}).

\begin{lemma}
\label{L:ljp construction}
    Let $T \in \F$ and $S$ be a subtree of $T$. Suppose that $B_{Q(S)}$ has a $D^{-1}$-corkscrew point on the $\pm$ side of $Q(S)$ with $D$-non-tangential access to a subset $F \subset Q(S)$. Then, for every $Q \in S$, $z_{Q}^{\pm}$ has $(3D)$-non-tangential access to $F \cap Q$.
\end{lemma}

\proof Let $z_{0}$ be a $D^{-1}$-corkscrew point of $B_{Q(S)}$ with $D$-non-tangential access to $F$, and assume for simplicity that it lies on the $+$ side of $Q(S)$. The lemma will be proven following an inductive argument, which we describe next. Fix a point $\zeta \in F$, and let $\gamma_{0}$ be a $D$-non-tangential path from $z_{0}$ to $\zeta$. Then, let $Q$ be a cube in $S$ which contains $\zeta$, and assume that there is a path $\gamma_{Q}$ from $z_{Q}^{+}$ to $\zeta$ which satisfies the following properties:
\begin{enumerate}
    \item It is $(3D)$-non-tangential.
    \item Let $x_{Q}$ be the first point where $\gamma_{Q}$ intersects the strip $N_{Q}$ (see Definition \ref{D:sides}), and let $\gamma^{0}_{Q} = \gamma_{Q}[x_{Q}, \zeta]$ be the ending part of $\gamma_{Q}$. Then, $\gamma_{Q}^{0}$ is $D$-non-tangential.
\end{enumerate}
Now, consider the unique dyadic child $Q' \in \Child(Q)$ which contains $\zeta$. Assuming $Q' \in S$ (otherwise, $Q$ is a minimal cube of $S$, and the inductive process ends for $\zeta$), we will construct a path $\gamma_{Q'}$ from $z_{Q'}^{+}$ to $\zeta$ which satisfies the same two properties.

\medskip

\noindent \emph{Claim 1.} $x_{Q}$ lies on the $+$ side of $Q$.

\medskip

Assume it is not. Then, the path $\gamma_{Q}$ must have a length of at least $K \ell(Q)$ to go from $z_{Q}^{+}$ to $x_{Q}$ without crossing the strip $N_{Q}$, and then to reach $\zeta$. On the other hand, $\delta\left(z_{Q}^{+}\right) \leq 2\ell(Q)$, so
\begin{equation*}
    \frac{\Ha^{1}(\gamma_{Q})}{\delta\left(z_{Q}^{+}\right)} \geq K/2.
\end{equation*}
By our choice of $K$, this breaks the $(3D)$-non-tangentiality of $\gamma_{Q}$, hence the claim is proven.

\medskip

\noindent \emph{Claim 2.} $x_{Q} \in B(\zeta, \ell(Q'))$.

\medskip

Assume it does not hold. Then, on one hand we would have
\begin{equation*}
    \Ha^{1}\left(\gamma_{Q}^{0}\right) = \Ha^{1}\left(\gamma_{Q}[x_{Q}, \zeta]\right) \geq |x_{Q} - \zeta| \geq \ell(Q') = \ell(Q)/2.
\end{equation*}
On the other hand, by definition of $x_{Q}$ and because of the bilateral plane approximation of Eq. \eqref{EQ:plane approx}, we have $\delta\left(x_{Q}\right) \leq 3\eta \ell(Q)$. Therefore,
\begin{equation*}
    \frac{\Ha^{1}\left(\gamma_{Q}[x_{Q}, \zeta]\right)}{\delta\left(x_{Q}\right)} \geq (6\eta)^{-1}.
\end{equation*}
By our choice of $\eta$, this breaks the $D$-non-tangentiality of $\gamma_{Q}^{0}$, hence the claim is proven.

\medskip

Now, consider the plane $O_{Q'} = P_{T, Q'}+2\ell(Q')\nu_{T}$; that is, a translation of $P_{T, Q'}$ which contains $z_{Q'}^{+}$. Let $y_{Q'} = \proj_{O_{Q'}}(x_{Q})$ be the projection of $x_{Q}$ onto $O_{Q'}$. Then, we take the paths $\gamma_{1} = [z_{Q'}^{+}, y_{Q'}] \subset O_{Q'}$ and $\gamma_{2} = [y_{Q'}, x_{Q}]$, and let $\gamma_{Q'}$ be the concatenation of $\gamma_{1}$, $\gamma_{2}$ and $\gamma_{Q}^{0}$. Now, it is easy to see that
\begin{equation*}
    N_{Q'} \subset N_{Q}.
\end{equation*}
Therefore, the first point where $\gamma_{Q'}$ intersects $N_{Q'}$, which we denote by $x_{Q'}$ in accordance with the previous notation, comes after $x_{Q}$, the first point where $\gamma_{Q}$ intersects $N_{Q}$. Consequently,
\begin{equation*}
    \gamma_{Q'}^{0} = \gamma_{Q'}[x_{Q'}, \zeta] \subset \gamma_{Q}[x_{Q}, \zeta] = \gamma_{Q}^{0},
\end{equation*}
and $\gamma_{Q'}^{0}$ is $D$-non-tangential just like $\gamma_{Q}^{0}$. It only remains to prove that $\gamma_{Q'}$ is $(3D)$-non-tangential as a whole, i.e., to check the points $z$ in $\gamma_{1}$ and $\gamma_{2}$.

\medskip

Let $z \in \gamma_{2}$. By Claims 1 and 2 and elementary geometry, it follows that $\delta(z) \geq \eta \ell(Q) + |z - x_{Q}|$. Due to the $D$-non-tangentiality of $\gamma_{Q}^{0}$ and the fact that $\delta(x_{Q}) \leq 3\eta \ell(Q)$, we have
\begin{equation*}
    \Ha^{1}\left(\gamma_{Q}^{0}\right) \leq D\delta\left(x_{Q}\right) \leq 3D\eta \ell(Q).
\end{equation*}
Combining everything, we obtain
\begin{equation*}
\begin{split}
    \Ha^{1}(\gamma_{Q'}[z, \zeta])  = \Ha^{1}(\gamma_{Q}^{0}) + |x_{Q} - z| & \leq 3D\eta \ell(Q) + |x_{Q}-z|\\
    & \leq 3D(\eta \ell(Q) + |x_{Q}-z|) \leq 3D\delta(z).
\end{split}
\end{equation*}

Now, let $z \in \gamma_{1}$. First, by construction we have $\Ha^{1}(\gamma_{2}) \leq 2\ell(Q')$. Moreover, observe that Claim 2 implies that also $\Ha^{1}(\gamma_{1}) \leq 2\ell(Q')$. Indeed, $\gamma_{1}$ is the projection onto $O_{Q'}$ of the straight line segment between $x_{Q}$ and $\xi_{Q'}$, which has length
\begin{equation*}
    |x_{Q} - \xi_{Q'}| \leq |x_{Q} - \zeta|+|\zeta-\xi_{Q'}| \leq 2\ell(Q').
\end{equation*}
Hence, $\Ha^{1}(\gamma_{2})+\Ha^{1}(\gamma_{1}) \leq 4\ell(Q')$. On the other hand, by construction we have $\delta(z) \geq 2\ell(Q') - \eta\ell(Q')$, which is at least $(5/3)\ell(Q')$, for instance. Therefore, we finally obtain
\begin{equation*}
\begin{split}
    \Ha^{1}\left(\gamma_{Q'}[z, \zeta]\right) \leq \Ha^{1}\left(\gamma_{Q'}\right)& \leq \Ha^{1}(\gamma_{Q}^{0}) + \Ha^{1}(\gamma_{2}) +\Ha^{1}(\gamma_{1})\\
    & \leq D\delta(x_{Q}) + 4\ell(Q') \\
    & \leq 3D\eta \ell(Q) + 4\ell(Q')\leq 5\ell(Q') < 3D\delta(z).
\end{split}
\end{equation*}
To complete the induction, we only need to find an initial path from $z_{Q(S)}^{+}$ to $\zeta$. But since $z_{0}$ lies on the $+$ side of $Q(S)$, and since $\gamma_{0}$ is $D$-non-tangential, we can define the initial path $\gamma_{Q(S)}$ in a very similar way, and it satisfies both required properties by the same arguments.

\medskip

This way, given any cube $Q \in S$ which contains $\zeta$, we have found that $z_{Q}^{+}$ has $(3D)$-non-tangential access to $\zeta$. This is true for every point $\zeta \in F$, so the lemma is proven. \qed

\subsection{Partitioning the trees}
\label{SEC:stopping time}

Let $T$ be any tree of $\F$, and take any cube $R \in T$. Using VWLJ, we may consider a $D^{-1}$-corkscrew point of $B_{R}$, which we write as $z_{R}^{0}$, and a subset $F_{R} \subset R$ with $\sigma(F_{R}) \geq \theta \sigma(R)$ to which $z_{R}^{0}$ has $D$-non-tangential access.

\medskip

We begin by defining the \emph{branch of $T$ starting from $R$} as
\begin{equation*}
    T(R) = \{Q \in T:Q \subset R\}.
\end{equation*}
Then, we define the classes of \emph{good} and \emph{bad cubes} of $T(R)$ as follows:
\begin{equation*}
\begin{split}
    \Bad(R) &= \{Q \in T(R): \sigma(Q \cap F_{R}) < (\theta /2) \sigma(Q)\},\\
    \Good(R) &= \{Q \in T(R): \sigma(Q \cap F_{R}) \geq  (\theta /2) \sigma(Q)\} = T(R) \setminus \Bad(R).
\end{split}
\end{equation*}
By definition, $R \in \Good(R)$. Next, we define the sets of \emph{very bad} and \emph{quite good cubes}:
\begin{equation*}
    \begin{split}
        \VBad(R) &= \{Q \in T(R):\Sib(Q) \subset \Bad(R)\},\\
        \QGood(R) &= \{Q \in T(R):\Sib(Q) \cap \Good(R) \neq \varnothing\} = T(R)\setminus \VBad(R).
    \end{split}
\end{equation*}
Clearly, $\VBad(R) \subset \Bad(R)$ and $\Good(R) \subset \QGood(R)$. Finally, we define the \emph{stopping cubes} as the maximal very bad cubes. Precisely,
\begin{equation*}
    \Stop(R) = \{Q \in T(R): Q \in \VBad(R) \text{, and if $Q \subsetneq Q' \subset R$, then $Q' \in \QGood(R)$}\}.
\end{equation*}
We also consider the union of the stopping cubes,
\begin{equation*}
    E_{\Stop}(R) = \bigcup_{Q \in \Stop(R)} Q.
\end{equation*}
Then, we define the \emph{chopped branch}
\begin{equation*}
    \Chop(R) = T(R)\setminus \bigcup_{Q \in \Stop(R)} T(Q),
\end{equation*}
where we eliminate the branches starting from stopping cubes. It is a simple exercise to show that the cubes in $\Stop(R)$ are pairwise disjoint, that $\Chop(R)$ is coherent, and that every cube in $\Chop(R)$ belongs to $\QGood(R)$.

\medskip

Next, we will use this construction to partition $T$ into disjoint subtrees. We begin with $\Roots_{0}(T) = \{Q(T)\}$. Then, for any integer $k \geq 0$, if we have constructed a collection $\Roots_{k}(T)$ of pairwise disjoint cubes of $T$, we define
\begin{equation*}
    \Roots_{k+1}(T) = \bigcup_{R \in \Roots_{k}(T)}\Stop(R),
\end{equation*}
which is again a collection of pairwise disjoint cubes of $T$. Then, we define the full set of roots as
\begin{equation*}
    \Roots(T) = \bigcup_{k = 0}^{\infty}\Roots_{k}(T).
\end{equation*}
Finally, consider
\begin{equation*}
    \Subtrees(T) = \left\{\Chop(R):R \in \Roots(T)\right\}.
\end{equation*}
This way, we have partitioned each $T \in \F$ into a set of disjoint subtrees of $T$,
\begin{equation*}
    T = \bigcup_{S \in \Subtrees(T)} S.
\end{equation*}

\begin{lemma}
\label{L:tree subdivision}
    For each $T \in \F$, the following holds:
    \begin{enumerate}[label=(\alph*)]
        \item For each $S \in \Subtrees(T)$, there is a choice of side $\Sigma(S) \in \{+,-\}$ such that for every $Q' \in S$, there is a dyadic sibling $Q \in \Sib(Q')$ of $Q'$ and a subset $F_{Q} \subset Q$ with $\sigma(F_{Q}) \geq (\theta/2)\sigma(Q)$ to which $z_{Q}^{\Sigma(S)}$ has $(3D)$-non-tangential access.
        
        \item The following packing condition holds: for any $R \in \Roots(T)$,
        \begin{equation*}
            \sum_{\substack{Q \in \Roots(T)\\ Q \subset R}}\sigma(Q) \lesssim \theta^{-1}\sigma(R).
        \end{equation*}
    \end{enumerate}
\end{lemma}

\proof \emph{(a)} First of all, Remark \ref{R:ljp} ensures $z_{Q(S)}^{0}$ lies on one side of $Q(S)$; we call that side $\Sigma(S)$. By construction, for every $Q' \in S$, there is a dyadic sibling $Q \in \Sib(Q')$ of $Q'$ such that $Q \in \Good(Q(S))$. By definition, this means that $\sigma(Q \cap F_{Q(S)}) \geq (\theta / 2)\sigma(Q)$. Finally,  applying Lemma \ref{L:ljp construction} to the subset $F_{Q(S)}$, we obtain that $z_{Q}^{\Sigma(S)}$ has $(3D)$-non-tangential access to all of $F_{Q} = F_{Q(S)}\cap Q$.

\medskip

\noindent \emph{(b)} We begin by claiming that for any $R \in T$, it holds that
\begin{equation*}
    \sigma\left(E_{\Stop}(R)\right) \leq \left(1 - \frac{\theta}{2}\right)\sigma(R).
\end{equation*}
We may assume $\Stop(R)$ is non-empty, otherwise the claim is trivial. Then, assuming the previous bound does not hold for some $R \in T$, we have $\sigma\left(R \setminus E_{\Stop}(R)\right) \leq \frac{\theta}{2}\sigma(R)$, so in particular
\begin{equation*}
    \sigma(F_{R} \setminus E_{\Stop}(R)) \leq \frac{\theta}{2}\sigma(R).
\end{equation*}
Then, every $Q \in \Stop(R)$ is in $\VBad(R) \subset \Bad(R)$, hence $\sigma(Q \cap F_{R}) < (\theta / 2) \sigma(Q)$. Therefore,
\begin{equation*}
    \begin{split}
        \frac{\theta}{2}\sigma(R) & \leq \sigma(F_{R}) - \sigma\left(F_{R} \setminus E_{\Stop}(R)\right) \\
        & = \sigma\left(F_{R} \cap E_{\Stop}(R)\right)\\
        & = \sum_{Q \in \Stop(R)}\sigma(F_{R}\cap Q) < \frac{\theta}{2}\sum_{Q \in \Stop(R)}\sigma(Q) \leq \frac{\theta}{2}\sigma(R),
    \end{split}
\end{equation*}
where in the last step we have used the disjointness of the cubes in $\Stop(R)$. This is a contradiction, thus the claim is proven.

Now, let $R \in \Roots(T)$, and $k_{0} \geq 0$ be the integer such that $R \in \Roots_{k_{0}}(T)$. Then, take any integer $k \geq k_{0}$ and any cube $Q \in \Roots_{k+1}(T)$ such that $Q \subset R$. Let $Q' \in \Roots_{k}(T)$ be the cube such that $Q \in \Stop(Q')$. We claim that $Q' \subset R$. Indeed, there must be one $R' \in \Roots_{k_{0}}(T)$ such that $Q' \subset R'$, so on one hand we have $Q \subset Q' \subset R'$ while on the other hand $Q \subset R$. Since the cubes in $\Roots_{k_{0}}(T)$ are pairwise disjoint, we must have $R = R'$, which proves the claim. Therefore,
\begin{equation*}
\begin{split}
    \sum_{\substack{Q\in \Roots_{k+1}(T)\\ Q \subset R}}\sigma(Q) &= \sum_{\substack{Q' \in \Roots_{k}(T)\\ Q' \subset R}}\sum_{Q \in \Stop(Q')}\sigma(Q)\\
    & = \sum_{\substack{Q' \in \Roots_{k}(T)\\ Q' \subset R}}\sigma(E_{\Stop}(Q'))\\
    & \leq \left(1-\frac{\theta}{2}\right)\sum_{\substack{Q' \in \Roots_{k}(T)\\ Q' \subset R}}\sigma(Q').
\end{split}
\end{equation*}
By induction, for every $k \geq k_{0}$ we obtain
\begin{equation*}
    \sum_{\substack{Q \in \Roots_{k}(T)\\ Q \subset R}} \sigma(Q) \leq \left(1 - \frac{\theta}{2}\right)^{k - k_{0}}\sigma(R),
\end{equation*}
so finally
\begin{equation*}
\begin{split}
    \sum_{\substack{Q \in \Roots(T)\\ Q \subset R}} \sigma(Q) &= \sum_{k = k_{0}}^{\infty}\sum_{\substack{Q \in \Roots_{k}(T)\\ Q \subset R}}\sigma(Q)\\
    & \leq \sigma(R)\sum_{k = 0}^{\infty}\left(1-\frac{\theta}{2}\right)^{k} = 2\theta^{-1}\sigma(R),
\end{split}
\end{equation*}
which proves (b). \qed

\medskip

Finally, we consider the collection of all subtrees
\begin{equation*}
    \F^{\ast} = \bigcup_{T \in \F}\Subtrees(T).
\end{equation*}

\begin{lemma}
\label{L:carleson packing trees}
The maximal cubes of the trees in $\F^{\ast}$ satisfy a Carleson packing condition: for every $R \in \D_{\sigma}$,
\begin{equation*}
    \sum_{\substack{S \in \F^{\ast}\\ Q(S) \subset R}}\sigma(Q(S)) \lesssim \sigma(R),
\end{equation*}
with packing constant depending on $\theta$ and the $n$-UR and $n$-ADR constants.
\end{lemma}

\proof Let $R \in \D_{\sigma}$. For every $S \in \F^{\ast}$, there is a unique tree $T \in \F$ such that $S$ belongs to $\Subtrees(T)$, and in particular $Q(S) \subset Q(T)$. We denote it by $T_{S}$. We may decompose the set of all $S \in \F^{\ast}$ for which $Q(S) \subset R$ into the following two classes:
\begin{equation*}
    \begin{split}
        \mathcal{I}_{1} &= \{S \in \F^{\ast} : Q(S) \subset R\text{ and }Q(T_{S}) \subset R\},\\
        \mathcal{I}_{2} &= \{S \in \F^{\ast} : Q(S) \subset R\text{ and }Q(T_{S}) \not\subset R\}.
    \end{split}
\end{equation*}
Using the Carleson packing condition on the maximal cubes of the trees in $\F$, together with the packing condition of point (b) of Lemma \ref{L:tree subdivision}, we can bound the contributions from $\mathcal{I}_{1}$:
\begin{equation*}
    \begin{split}
        \sum_{S \in \mathcal{I}_{1}}\sigma(Q(S)) &= \sum_{\substack{T \in \F \\ Q(T) \subset R}} \sum_{\substack{Q \in \Roots(T)}}\sigma(Q)\\
        & \lesssim \theta^{-1}\sum_{\substack{T \in \F \\ Q(T) \subset R}} \sigma(Q(T)) \lesssim \sigma(R).
    \end{split}
\end{equation*}

Next, we bound the contributions coming from $\mathcal{I}_{2}$. Assume that the latter class is non-empty. Then, we claim that $R$ belongs to one single tree $T_{0}$ such that $T_{S} = T_{0}$ for every $S \in \mathcal{I}_{2}$. Indeed, take any subtree $S \in \mathcal{I}_{2}$. We have $Q(S) \subset R$, and also $Q(S) \subset Q(T_{S})$, so $Q(T_{S}) \cap R \neq \varnothing$. Since $Q(T_{S}) \not\subset R$, we necessarily have $R \subset Q(T_{S})$, thus $Q(S) \subset R \subset Q(T_{S})$. Due to the coherency of $T_{S}$ we infer that $R \in T_{S}$. This is true for every $S \in \mathcal{I}_{2}$, and since the trees of $\F$ are disjoint, every $T_{S}$ coming from $S \in \mathcal{I}_{2}$ must be the same tree, and we call it $T_{0}$. This way, we find that all $Q(S)$ for $S \in \mathcal{I}_{2}$ belong to $\Roots(T_{0})$. Then, let
\begin{equation*}
    \mathcal{I}_{3} = \{S \in \mathcal{I}_{2}:\text{there is no $S' \in \mathcal{I}_{2}$ such that $Q(S) \subsetneq Q(S')\subset R$}\},
\end{equation*}
that is, the subcollection of maximal subtrees inside the class $\mathcal{I}_{2}$. The cubes in $\{Q(S): S \in \mathcal{I}_{3}\}$ are pairwise disjoint and contained in $R$, so
\begin{equation*}
    \sum_{S \in \mathcal{I}_{3}}\sigma(Q(S)) \leq \sigma(R).
\end{equation*}
Finally,
\begin{equation*}
    \sum_{\substack{S \in \mathcal{I}_{2}}}\sigma(Q(S)) = \sum_{S \in \mathcal{I}_{3}}\sum_{\substack{Q \in \Roots(T_{0})\\Q \subset Q(S)}} \sigma(Q) \lesssim \theta^{-1}\sum_{S \in \mathcal{I}_{3}}\sigma(Q(S)) \leq \theta^{-1}\sigma(R).
\end{equation*}
Combining both bounds we obtain the result. \qed

\subsection{Constructing the NTP}

From now on, we may refer to the elements of $\F^{\ast}$ as trees themselves, instead of treating them as subtrees of trees of $\F$. For each tree $S \in \F^{\ast}$, we choose the side $\Sigma(S) \in \{+, -\}$ granted by point (a) of Lemma \ref{L:tree subdivision}. Then, we define 
\begin{equation*}
    W = \bigcup_{S \in \F^{\ast}} \Omega_{S}^{\Sigma(S)}.
\end{equation*}
We will write $\Sigma(Q) = \Sigma(S)$ whenever $Q \in S$, which is well defined because the trees $S$ are disjoint. Moreover, we define the \emph{boundary of the collection of trees},
\begin{equation*}
    \partial \F^{\ast} = \bigcup_{S \in \F^{\ast}} \partial S.
\end{equation*}

Notice that $\partial W$ consists of two types of points: points in the boundaries of $W_{Q}^{\Sigma(Q)}$, and limits of sequences of points belonging to different regions $W_{Q}^{\Sigma(Q)}$. The latter are all contained in $E$. Moreover, from Lemma \ref{L:boundary}, we know that if $Q \in S\setminus \partial S$ for some $S \in \F^{\ast}$, then $\cl\big(W_{Q}^{\Sigma(S)}\big) \subset \Omega_{S}^{\Sigma(S)} \subset W$, so no point of $\partial W_{Q}^{\Sigma(S)}$ belongs to $\partial W$, because $W$ is open. Hence,
\begin{equation}
\label{EQ:boundary of W inclusion}
        \partial W \subset E \cup \bigcup_{Q \in \partial \F^{\ast}}\partial W_{Q}^{\Sigma(Q)}.
\end{equation}

\begin{lemma}
\label{L:full boundary}
    The cubes in $\partial \F^{\ast}$ satisfy a Carleson packing condition: for every $R \in \D_{\sigma}$,
    \begin{equation*}
        \sum_{\substack{Q \in \partial \F^{\ast}\\Q \subset R}} \sigma(Q) \lesssim \sigma(R),
    \end{equation*}
with packing constant depending on $\theta$ and the $n$-UR and $n$-ADR constants.
\end{lemma}

\proof Let $R \in \D_{\sigma}$. In a similar way as we have argued in the proof of Lemma \ref{L:carleson packing trees}, we deduce that if there is some $S \in \F^{\ast}$ with $Q(S) \not\subset R$ such that it contains a cube $Q \subset R$, then $R$ itself belongs to $S$. Therefore, there is at most one such tree, and in case it exists we call it $S_{0}$. Then, using the Carleson packing conditions of Lemma \ref{L:carleson packing trees} and Lemma \ref{L:boundary of a tree}, we obtain
\begin{equation*}
\begin{split}
    \sum_{\substack{Q \in \partial \F^{\ast}\\Q \subset R}}\sigma(Q) & \leq \sum_{\substack{Q \in \partial S_{0}\\Q \subset R}}\sigma(Q) + \sum_{\substack{S \in \F^{\ast}\\Q(S) \subset R}} \sum_{\substack{Q\in \partial S\\ Q \subset Q(S)}} \sigma(Q)\\
    & \lesssim \sigma(R) + \sum_{\substack{S \in \F^{\ast}\\Q(S) \subset R}} \sigma(Q(S)) \\
    & \lesssim \sigma(R).
\end{split}
\end{equation*}
\qed

We are now ready to prove Theorem \ref{THM:thm 2}.

\medskip

\noindent \emph{Proof of Theorem \ref{THM:thm 2}}. We will prove that $W$ is an NTP for $\Omega_{0}$. We will address each property required by Definition \ref{D:good subsets} one by one.

\medskip

\noindent \emph{Property 1. Corkscrew condition.} 

\medskip

Let $\xi \in E$. Due to the Carleson packing condition on $\B$ (the bad cubes of the bilateral Corona decomposition; see Lemma \ref{L:bilateral corona decomposition}), given any $0 < r < \diam(\partial W) \lesssim \diam(E)$, using standard arguments we can find a cube $Q \in \G$ such that $Q \subset \Delta(\xi, r/2)$ and $6\ell(Q) < r \lesssim \ell(Q)$, with comparability constant depending on the Carleson packing constant of $\B$ (i.e., on the $n$-UR constant of $E$). Since $\G = \cup_{S \in \F^{\ast}}S$, there is some tree $S$ which contains $Q$. Since we have chosen $\ell(Q)$ not to be too large, it is elementary to check that
\begin{equation*}
    B\left(z_{Q}^{\Sigma(Q)}, \ell(Q)/2\right) \subset W_{Q}^{\Sigma(Q)} \cap B(\xi,r) \subset W \cap B(\xi,r).
\end{equation*}
Therefore, $z_{Q}^{\Sigma(Q)}$ is a corkscrew point of $W \cap B(\xi, r)$.

Now, let $x \in \partial W \setminus E$. By Eq. \eqref{EQ:boundary of W inclusion}, there is $S \in \F^{\ast}$ and $Q \in S$ such that $x \in \partial W_{Q}^{\Sigma(Q)}$, hence $\left|x - \xi_{Q}\right| \leq 6\ell(Q)$. For $0 < r \leq 12\ell(Q)$, we can take any of the corkscrew points of $W_{Q}^{\Sigma(Q)} \cap B(x,r)$, which trivially exist. For $12\ell(Q) < r < \diam(\partial W)$, we have $B(\xi_{Q}, r/2) \subset B(x, r)$, and we may choose a corkscrew point of $W \cap B(\xi_{Q}, r/2)$ as in the initial case.

\medskip 

\noindent \emph{Property 2. Upper $n$-growth of $\partial W$.}

\medskip

Since $E$ is $n$-ADR by assumption, it suffices to prove that for every $x \in \R^{n+1}$ and $0 < r < \infty$ we have
\begin{equation*}
    \Ha^{n}\left((\partial W \setminus E) \cap B(x, r)\right) \lesssim r^{n}.
\end{equation*}
Due to Eq. \eqref{EQ:boundary of W inclusion}, only the cubes in $\partial \F^{\ast}$ can make a non-trivial contribution to this boundary. Namely,
\begin{equation*}
    \Ha^{n}((\partial W\setminus E) \cap B(x,r)) \leq \sum_{\substack{Q \in \partial \F^{\ast}}}\Ha^{n}\left(\partial W_{Q}^{\Sigma(Q)}\cap B(x,r)\right).
\end{equation*}
Thus, it is a matter of using the Carleson packing condition satisfied by $\partial \F^{\ast}$ (see Lemma \ref{L:full boundary}) and the trivial $n$-ADR of $\partial W_{Q}^{\Sigma(Q)}$. However, this will require some work. We begin by splitting the meaningful cubes into the following two classes:
\begin{equation*}
\begin{split}
    \mathcal{I}_{\text{small}} & = \left\{Q \in \partial \F^{\ast}:\partial W_{Q}^{\Sigma(Q)}\cap B(x, r) \neq \varnothing,\ \ell(Q) \leq r\right\},\\
    \mathcal{I}_{\text{large}} &= \left\{Q \in \partial \F^{\ast}:\partial W_{Q}^{\Sigma(Q)}\cap B(x, r) \neq \varnothing,\ \ell(Q) > r \right\}.
\end{split}
\end{equation*}

We begin by bounding the contribution coming from $\mathcal{I}_{\text{small}}$. Fix a cube $Q_{\ast} \in \mathcal{I}_{\text{small}}$, and let $Q'$ be any other cube in $\mathcal{I}_{\text{small}}$. Since both $\partial W_{Q_{\ast}}^{\Sigma(Q_{\ast})}$ and $\partial W_{Q'}^{\Sigma(Q')}$ intersect $B(x,r)$, we have
\begin{equation}
\label{EQ:near qq}
    \begin{split}
        |\xi_{Q_{\ast}}-\xi_{Q'}| &\leq 6\ell(Q_{\ast}) + 2r +6\ell(Q')\leq 14r.
    \end{split}
\end{equation}
Therefore, every cube in $\mathcal{I}_{\text{small}}$ is contained in $\Delta(\xi_{Q_{\ast}}, 15r)$. Now, we may cover the latter with a family of pairwise disjoint cubes $\{R_{i}\}_{i = 1}^{M_{1}} \subset \D_{\sigma}$ of the same generation such that $r \leq \ell(R_{i}) < 2r$ for every $i$. This way, we guarantee that for any $Q \in \mathcal{I}_{\text{small}}$, there is some $i$ such that $Q \subset R_{i}$. We may also require that every $R_{i}$ intersects $\Delta(\xi_{Q_{\ast}}, 15r)$, so that each $R_{i}$ is a subset of $\Delta(\xi_{Q_{\ast}}, 17r)$. Now, given any $R \in \D_{\sigma}$, using that $\Ha^{n}\left(\partial W_{Q}^{\Sigma(Q)}\right) \approx \ell(Q)^{n} \approx \sigma(Q)$ (which is granted by construction, with comparability constants depending only on $n$ and $C$), we have
\begin{equation*}
    \sum_{\substack{Q \in \partial \F^{\ast}\\Q\subset R}} \Ha^{n}\left(\partial W_{Q}^{\Sigma(Q)}\right) \lesssim \sum_{\substack{Q \in \partial \F^{\ast}\\Q\subset R}}\sigma(Q) \lesssim \sigma(R),
\end{equation*}
where in the last step we have used the Carleson packing condition of Lemma \ref{L:full boundary}. Finally, combining everything we obtain
\begin{equation*}
\begin{split}
    \sum_{Q \in \mathcal{I}_{\text{small}}} \Ha^{n}\left(\partial W_{Q}^{\Sigma(Q)}\cap B(x,r)\right) & \leq  \sum_{Q \in \mathcal{I}_{\text{small}}} \Ha^{n}\left(\partial W_{Q}^{\Sigma(Q)}\right) \\
    &\lesssim \sum_{i = 1}^{M_{1}}\sum_{\substack{Q \in \partial \F^{\ast}\\ Q \subset R_{i}}} \sigma(Q) \\
    &\lesssim \sum_{i = 1}^{M_{1}}\sigma(R_{i}) \leq \sigma(\Delta(\xi_{Q_{\ast}},17r)) \lesssim r^{n}.
\end{split}
\end{equation*}

Next, we bound the contributions coming from $\mathcal{I}_{\text{large}}$. It will be enough to find a uniform bound $|\mathcal{I}_{\text{large}}| \leq M$. If this holds, then using the trivial $n$-ADR of $\partial W_{Q}^{\Sigma(Q)}$ we deduce
\begin{equation*}
    \sum_{Q \in \mathcal{I}_{\text{large}}} \Ha^{n}\left(\partial W_{Q}^{\Sigma(Q)} \cap B(x, r)\right) \lesssim Mr^{n}.
\end{equation*}
In order to bound $|\mathcal{I}_{\text{large}}|$, we will show that the side lengths of any pair of cubes $Q_{1}, Q_{2} \in \mathcal{I}_{\text{large}}$ must be comparable. Without loss of generality, we may assume $\ell(Q_{1}) \leq \ell(Q_{2})$. Let $T \in \F$ be such that $Q_{2} \in T$. Similarly as in the derivation of Eq. \eqref{EQ:near qq}, we find
\begin{equation}
\label{EQ:gr2}
    |\xi_{Q_{1}} - \xi_{Q_{2}}| \leq 6\ell(Q_{1}) + 2r + 6\ell(Q_{2}) \leq 14\ell(Q_{2}),
\end{equation}
using that $r \leq \ell(Q_{2})$, by definition of $\mathcal{I}_{\text{large}}$. This implies $\xi_{Q_{1}} \in \Delta_{Q_{2}}^{\ast}$ (and this is precisely why we require $K > 14$), hence it holds that $|(\xi_{Q_{1}} - \xi_{Q_{2}})\cdot \nu_{T}| \leq \eta \ell(Q_{2})$. Let us assume that $\Sigma(Q_{2}) = +$ to ease the notation, and let $y \in \partial W_{Q_{2}}^{+}\cap B(x,r)$, which satisfies
\begin{equation*}
    |(x-y)\cdot \nu_{T}| \leq |x-y| \leq r,\quad \text{and}\quad (y-\xi_{Q_{2}})\cdot \nu_{T} \geq \ell(Q_{2}).
\end{equation*}
On one hand, using the previous two bounds we have
\begin{equation*}
    (x - \xi_{Q_{2}})\cdot \nu_{T} = (x - y)\cdot \nu_{T} + (y - \xi_{Q_{2}})\cdot \nu_{T} \geq -r + \ell(Q_{2}).
\end{equation*}
On the other hand, since $|x - \xi_{Q_{1}}| \leq 6\ell(Q_{1})+r < 7\ell(Q_{1})$, we can bound
\begin{equation*}
    \begin{split}
        (x - \xi_{Q_{2}})\cdot \nu_{T} &= (x - \xi_{Q_{1}})\cdot \nu_{T} + (\xi_{Q_{1}} - \xi_{Q_{2}})\cdot \nu_{T} \\
        &\leq |x - \xi_{Q_{1}}| + |(\xi_{Q_{1}} - \xi_{Q_{2}})\cdot \nu_{T}| \\
        &< 7\ell(Q_{1}) + \eta \ell(Q_{2}).
    \end{split}
\end{equation*}
Combining the previous two bounds, we obtain
\begin{equation*}
    \ell(Q_{2}) - r < 7\ell(Q_{1}) + \eta \ell(Q_{2}).
\end{equation*}
Using that $r < \ell(Q_{1})$, and since $\eta < 1/2$, we find $\ell(Q_{2}) < 16\ell(Q_{1})$, and hence
\begin{equation*}
    \ell(Q_{1}) \leq \ell(Q_{2}) < 16\ell(Q_{1}).
\end{equation*}
This tells us that there is only a bounded number of different generations of cubes in $\mathcal{I}_{\text{large}}$. In fact, there are at most $\log_{2}(16) = 4$. Now, for any $j$ we consider the subcollection $\mathcal{I}_{\text{large}}^{(j)} = \mathcal{I}_{\text{large}}\cap \D_{\sigma, j}$ consisting of cubes in $\mathcal{I}_{\text{large}}$ of generation $j$. Also, we let $j_{0}$ be the smallest such that $\mathcal{I}_{\text{large}}^{(j_{0})}$ is non-empty and let $Q_{0} \in \mathcal{I}_{\text{large}}^{(j_{0})}$ (i.e., $j_{0}$ is chosen so that $\ell(Q_{0})$ is the largest possible). Using Eq. \eqref{EQ:gr2} again, we find that for any $j_{0} \leq j < j_{0}+4$ (for any other value of $j$, $\mathcal{I}_{\text{large}}^{(j)}$ is empty), any $Q \in \mathcal{I}_{\text{large}}^{(j)}$ is a subset of $\Delta(\xi_{Q_{0}}, 15\ell(Q_{0}))$. Moreover, the cubes in $\mathcal{I}_{\text{large}}^{(j)}$ are pairwise disjoint since they belong to the same generation. By the $n$-ADR of $E$, we find
\begin{equation*}
     \left|\mathcal{I}_{\text{large}}^{(j)}\right|2^{-jn} \lesssim \sum_{Q \in \mathcal{I}_{\text{large}}^{(j)}}\sigma(Q) \leq \sigma(\Delta(\xi_{Q_{0}}, 15\ell(Q_{0}))) \lesssim 2^{-j_{0}n},
\end{equation*}
and thus $\left|\mathcal{I}_{\text{large}}^{(j)}\right|$ is uniformly bounded. Consequently, $\left|\mathcal{I}_{\text{large}}\right|$ is also uniformly bounded by four times the bound obtained for a single generation. This finishes the proof of Property 2. All comparability constants depend only on $\theta$ and the $n$-UR and $n$-ADR constants.

\medskip

\noindent \emph{Property 3. $E \subset \partial W$.}

\medskip

When proving Property 1, for each $\xi \in E$ and $0 < r< \diam(\partial W)$ we obtained a corkscrew ball $B \subset W \cap B(\xi, r)$. Taking $r \to 0$, we find $\xi \in \cl(W)$, hence $\xi \in \partial W$.

\medskip 

\noindent \emph{Property 4. For any $x \in \cl(W)\setminus E$, there is $F \subset E \cap B(x, N\delta(x))$ with $\sigma(F) \gtrsim \delta(x)^{n}$ such that $x$ has non-tangential access to $F$.}

\medskip

Let $x \in \cl(W) \setminus E$. Either $x \in W$ or $x \in \partial W \setminus E$, and by definition of $W$ and Eq. \eqref{EQ:boundary of W inclusion} in both cases there is a cube $Q_{0}$ belonging to a tree $S \in \F^{\ast}$ such that $x \in \cl \left(W_{Q_{0}}^{\Sigma(Q_{0})}\right)$. We let $T \in \F$ be such that $S \in \Subtrees(T)$, and to ease the notation we suppose $\Sigma(Q_{0}) = +$.

Now, by point (a) of Lemma \ref{L:tree subdivision}, there is $Q \in \Sib(Q_{0})$ and a subset $F_{Q} \subset Q$ with $\sigma(F_{Q}) \geq (\theta / 2)\sigma(Q)$ to which $z_{Q}^{+}$ has $(3D)$-non-tangential access. Since $\ell(Q) = \ell(Q_{0})$, we have
\begin{equation*}
|x - \xi_{Q}| \leq |x - \xi_{Q_{0}}| + |\xi_{Q_{0}}-\xi_{Q}| \leq 6\ell(Q) + \ell(P(Q)) = 8\ell(Q).
\end{equation*}
Therefore, using that $2^{-1}\ell(Q) \leq \delta(x) \leq 6\ell(Q)$ (which follows by construction; see Eq. \eqref{EQ:diameter WQ}), we have $\sigma(F_{Q}) \gtrsim \theta\ell(Q)^{n} \gtrsim \theta\delta(x)^{n}$ and
\begin{equation*}
    F_{Q} \subset B(x, 9\ell(Q)) \subset B(x, 18\delta(x)).
\end{equation*}
Hence, we may take the harmless absolute constant $N = 18$, and it only remains to show that $x$ has non-tangential access to $F_{Q}$. Fix any point $\zeta \in F_{Q}$. We consider the straight line segments $\gamma_{1} = [x, z_{Q_{0}}^{+}]$ and $\gamma_{2} = [z_{Q_{0}}^{+}, z_{Q}^{+}]$, and let $\gamma_{3}$ be a $(3D)$-non-tangential path from $z_{Q}^{+}$ to $\zeta$. We will show that the concatenation of $\gamma_{1}$, $\gamma_{2}$ and $\gamma_{3}$, which we call $\gamma$, is a non-tangential path from $x$ to $\zeta$. It is only left to check it for points in $\gamma_{1}$ and $\gamma_{2}$. We begin with $\gamma_{2}$. We have
\begin{equation*}
\begin{split}
    |z_{Q_{0}}^{+}-z_{Q}^{+}| \leq |z_{Q_{0}}^{+}-\xi_{Q_{0}}| + |\xi_{Q_{0}}-\xi_{Q}| + |\xi_{Q} - z_{Q}^{+}|& \\
    \leq 2\ell(Q_{0}) + \ell(P(Q)) + 2\ell(Q) &= 6\ell(Q),
\end{split}
\end{equation*}
so $\Ha^{1}(\gamma_{2}) \leq 6\ell(Q)$. By elementary geometry and the bilateral plane approximation, it is easy to show that $\delta(z) \geq \ell(Q)$ for every $z \in \gamma_{2}$. Consequently,
\begin{equation*}
    \Ha^{1}(\gamma[z, \zeta]) \leq \Ha^{1}(\gamma_{2})+\Ha^{1}(\gamma_{3}) \leq 6\ell(Q) + 3D\delta(z_{Q}^{+}) \leq 6(1+D)\ell(Q) \leq 6(1+D)\delta(z).
\end{equation*}

Finally, we deal with $\gamma_{1}$. Since $|x - z_{Q_{0}}^{+}| \leq |x - \xi_{Q_{0}}| +|\xi_{Q_{0}} - z_{Q_{0}}^{+}| \leq 8\ell(Q)$, we have $\Ha^{1}(\gamma_{1}) \leq 8\ell(Q)$. Moreover, $\cl(W_{Q_{0}}^{+})$ is convex and contains both $x$ and $z_{Q_{0}}^{+}$, so $\gamma_{1} \subset \cl(W_{Q_{0}}^{+})$ and every $z \in \gamma_{1}$ satisfies $\delta(z) \geq \ell(Q)/2$ (again by Eq. \eqref{EQ:diameter WQ}). Hence,
\begin{equation*}
\begin{split}
    \Ha^{1}(\gamma[z, \zeta]) &\leq \Ha^{1}(\gamma_{1})+\Ha^{1}(\gamma_{2})+\Ha^{1}(\gamma_{3}) \\
    & \leq 8\ell(Q)+6\ell(Q) +6D\ell(Q) \leq (28 + 12D)\delta(z).
\end{split}
\end{equation*}
Therefore, $\gamma$ is a non-tangential path from $x$ to $\zeta$. Since $\zeta \in F_{Q}$ was arbitrary, $x$ has non-tangential access to $F = F_{Q}$, which finishes the proof. \qed

\mysection{Acknowledgements}

I want to thank Xavi Tolsa for introducing me to this problem and for his valuable advice.

\mysection{AI usage statement}

No AI tools were used in the research or writing of this work, except for grammar correction and proofreading.

\medskip

\bibliographystyle{amsalpha}
\bibliography{bibliography.bib}

\end{document}